%% file: main.tex
\documentclass[a4paper]{amsart}

\title[Undecidability in two-relator presentations and four-manifolds]{Undecidability in two-relator \\presentations and four-manifolds}

\date{14th December 2026}

\author{Joseph P. MacManus}

\author{Vladimir Vankov}

\address{School of Mathematics,  University of Bristol, Bristol, BS8 1UG, UK, and the Heilbronn Institute for Mathematical Research, Bristol, UK}
\email{joseph.macmanus@bristol.ac.uk, vlad.vankov@bristol.ac.uk}


\usepackage{amsfonts}
\usepackage{amsmath}
\usepackage{amsthm}
\usepackage{amssymb}
\usepackage{stmaryrd}
\usepackage{mathrsfs}  
\usepackage{mathtools}

\usepackage{graphicx}
\usepackage[dvipsnames]{xcolor}
\usepackage{tikz}
\usepackage{quiver}

\usepackage{fancyref}
\usepackage{todonotes}

\usepackage[abbrev,alphabetic]{amsrefs}

\usepackage[colorlinks]{hyperref} 
\hypersetup{
    linkcolor=red,
    citecolor=blue,
}

\usepackage{epigraph}
\input{commands}

\begin{document}

\begin{abstract}
    We exhibit a two-relator group into which every finitely presented group embeds. In particular, this two-relator group has an undecidable word problem.
    Since one-relator groups have a solvable word problem, this is sharp. Our group also admits a two-relator semigroup presentation.

    We also prove that triviality is undecidable for two-generator, two-relator group presentations, resolving Magnus' problem on balanced presentations. 
    Together with work of Freedman, this implies that every connected closed triangulated 4-manifold, including the 4-sphere, is topologically unrecognisable.
\end{abstract}

\maketitle

\epigraph{%
  \emph{The general theory of two relation presentations
  is largely empty and one fears the worst.}%
}{---Donald J.~Collins (1986)}




\section{Introduction}

\subsection{Two-relator presentations}

One of the most classical topics of study in combinatorial and geometric group theory is the study of one-relator groups. That is,  finitely presented groups which admit a presentation containing just one defining relator. Their study was initiated in the early 1930s by Wilhelm Magnus, when he presented his famous \textit{Freiheitssatz} and subsequently gave a uniform solution to the word problem for one-relator groups \cite{Mag30,Mag32}. One-relator groups have since become a central topic of research within geometric group theory, proving to be an incredibly rich yet surprisingly structured class of groups.
There have been too many successes within the study of one-relator groups to even attempt to list here, and so for a detailed account of their history we direct the reader to the excellent survey of Linton and Nyberg-Brodda \cite{linton2025theory}.

In this paper we consider the `next level up' and study \emph{two-relator} groups. In a stark contrast to the theory of one-relator groups, the corpus of literature on two-relator groups is comparatively small. Finite groups admitting two-generator, two-relator presentations were already studied by Miller in 1909~\cite{Mil09}. 
Anshel extended Magnus' Freiheitssatz to a certain subclass of two-relator groups~\cite{Ans91}, and Bogley showed that Lyndon's identity theorem holds in this subclass~\cite{Bog91}.
Chebotar' constructed a two-generator, two-relator group containing $F_2\times F_2$, and hence a finitely generated subgroup with undecidable membership problem~\cite{Che78}.
Ol'shanskii and Sapir gave a two-generator, two-relator presentation of an infinite group with no nontrivial finite quotients~\cite{OS07}. The last two results already hint at how exotic two-relator groups can be. Here, we show that even universality is possible with just two defining relators.

Recall that a group is said to be \emph{universal} if it contains as a subgroup a copy of every finitely presented group, up to isomorphism. The first finitely presented universal group was constructed by Higman in 1961 \cite{Hig61}.
It is a trivial consequence of Magnus' solution to the word problem for one-relator groups that there does not exist a universal one-relator group, and so the natural question arises as to how many relators such a construction actually requires.
Boone and Collins gave an explicit 26-relator example \cite{boone1974embeddings}, which was later improved to 21 relators by Valiev \cite{Val77}. Recent constructions of Ren yielded examples with thirteen \cite{Ren26-13} and later three \cite{Ren26} defining relations.

A universal two-relator group was speculated to exist by Boone and Collins in 1974 \cite{boone1974embeddings}. 
We prove that one does indeed exist, and it even admits a two-relator \emph{semigroup} presentation.

\begin{alphtheorem}\label{thm:univ-2-rel}
    There exists a universal group which admits a two-generator, two-relator semigroup presentation.
\end{alphtheorem}

Note that a semigroup presentation which defines a group necessarily defines the same group when read as a group presentation. In particular, the group given by Theorem~\ref{thm:univ-2-rel} is a two-relator group.

Our example is a one-relator quotient of a Baumslag--Solitar group, where we impose the relation that the stable letter commutes with a carefully chosen word. 
One important consequence of the above is that Theorem~\ref{thm:univ-2-rel} implies that there exists a two-relator group with an undecidable word problem, answering Problem~9.29 of the Kourovka notebook \cite{khukhro2014unsolved}. The earliest explicit reference to this problem we could find lies in the appendix of Magnus' 1930 paper on the Freiheitssatz \cite{Mag30}. 

The problem of finding group presentations with few defining relators and an undecidable word problem has a long and rich history. The first such examples were discovered independently by Novikov \cite{Nov55} and Boone \cite{Boo59}. 
Boone's 1959 construction used thirty-two relators, Collins later obtained eighteen~\cite{Col66} and then
fourteen~\cite{Col69}, and Borisov~\cite{Bor69} reduced the number to twelve in 1969. Collins \cite{Col86} later gave a short, explicit presentation, addressing the total length of the
relations. 
The twelve-relator bound remained the best known
until Kegel, Li and Ren~\cite{KLR26} recently constructed a nine-relator
example, and Ren subsequently reduced this bound to three  in a recent Hexagon contribution \cite{Ren26}. 

The word problem for semigroups goes all the way back to Thue, who in 1914 asked whether one could decide if two words are equivalent under a finite collection of reversible substitutions \cite{Thu14}. 
In 1947, Markov and Post independently constructed finitely presented semigroups with undecidable word problems \cite{Mar47a,Mar47b,Pos47}---Markov's construction used thirty-three relations. In 1956, Scott and Tseytin independently announced examples which use just seven relations \cite{Sco56,Tse56,Tse58}. Makanin and Matiyasevich subsequently constructed examples with just five relators \cite{Mak66,Mat67canonical}, and in 1967 Matiyasevich announced an example with just two generators and three relations \cite{Mat67associative}. 
Our Theorem~\ref{thm:univ-2-rel} pushes this even further, down to two relators. 
One can also deduce from Theorem~\ref{thm:univ-2-rel} that there exists a semi-Thue system on two letters with just two rules for which the common descendant problem is undecidable, improving the three-rule bound of Matiyasevich and S\'enizergues \cite{MS05}; see Remark~\ref{rem:semi-thue} below.
The word problem for one-relator semigroups remains open, and is an active area of research; see \cite{NB21,NB22corr} for a good recent survey on this topic.

While the word problem is a `local' problem---existing within a fixed ambient (semi)group---we are also able to use our construction to say something about `global' problems; for example, one can ask whether a given presentation defines the trivial group. The undecidability of decision problems like this was studied by Adian \cite{Adi57b,Adi58} and Rabin \cite{Rab58}, who independently proved that every Markov property
is undecidable amongst the class of finitely presented groups. 

If one wishes to restrict their decision problem to a sub-class of groups, the notion of an {Adian--Rabin family} arises naturally. Recall that an effectively enumerable family $\mathscr F$ of finite presentations is an \emph{Adian--Rabin family} if there does not exist an algorithm which, given $P \in \mathscr F$, will decide whether $P$ defines the trivial group. 
In \cite{Ren26}, Ren constructs an Adian--Rabin family of two-generator, four-relator presentations.
It is a long-standing problem, attributed to Magnus, as to whether \emph{balanced} presentations form an Adian--Rabin family. That is, group presentations with the same number of generators and defining relators. This is recorded as Problem~1.12\footnote{Curiously, the recorded problem only asks about the triviality problem for balanced presentations on $n$ generators and $n$ relations, where $n > 2$. The omitted case is closely related to another question which Magnus raised in the appendix of \cite{Mag30}, where he asks for an algorithm to decide whether a given two-relator group admits a one-relator presentation. Such an algorithm, if it existed, would decide triviality for two-relator presentations. In particular, our Theorem~\ref{thm:ad-rab} rules out such a possibility.} in the Kourovka notebook \cite{khukhro2014unsolved}, and also as (FP1) in \cite{BMS2000}.

Our second result asserts that there exists an Adian--Rabin family of balanced two-generator, two-relator presentations, resolving Magnus' question.

\begin{alphtheorem}\label{thm:ad-rab}
    There exists an Adian--Rabin family of two-generator, two-relator presentations.
\end{alphtheorem}

In fact, the family $\mathscr F$ we construct in Theorem~\ref{thm:ad-rab} can be chosen such that every non-trivial group in $\mathscr F$ is universal. They also admit three-relator balanced semigroup presentations; see Remark~\ref{rem:p-semigroup-pres} below. 
Note that the triviality problem for one-relator presentations is well-known to be decidable, by the Freiheitssatz \cite{Mag30}.
Therefore Theorem~\ref{thm:ad-rab} is sharp in terms of generator and relation count.

We will deduce the statements of Theorems~\ref{thm:univ-2-rel} and \ref{thm:ad-rab} from an intermediate technical construction, which we have dubbed the \emph{Magic Word Theorem}. This statement takes in as input a finite presentation $G = \langle S \mid \mathcal R \rangle$ and a word $W$ in its generators, and outputs a new word $W_\ast$ on two letters (the `magic word'), which somehow encodes the entire algebraic structure of $G$, as well as the (non)triviality of $W$ in $G$. Roughly speaking, the magic word is `parsed' by a certain two-relator presentation of a group $\mathcal G^\varepsilon(W_\ast)$. If $W = 1$ in $G$, then the magic word will vanish in $\mathcal G^\varepsilon(W_\ast)$. If $W$ is nontrivial, then $\mathcal G^\varepsilon(W_\ast)$ will contain a central extension of $G$ as a subgroup. See Section~\ref{sec:MWT} below for a precise statement of this result, and Section~\ref{sec:applications} for details on how we deduce our main applications from this intermediary theorem.

The triviality problem for balanced presentations has a well-known topological reformulation. In particular, it is known to be equivalent to deciding whether a given finite 2-dimensional simplicial complex is contractible; see e.g. \cite{Bri15,Tan16,IanCollatz}. 
Thus, the following corollary follows almost immediately from the statement of Theorem~\ref{thm:ad-rab}. 

\begin{alphcor}\label{cor:contractible}
    It is undecidable whether a finite 2-dimensional simplicial complex is contractible.
\end{alphcor}

\begin{proof}
    Let $\mathscr F$ be the Adian--Rabin family of two-relator balanced presentations given by Theorem~\ref{thm:ad-rab}. We may assume without loss of generality that every presentation in $\mathscr F$ defines a perfect group, since triviality of the abelianisation is a decidable property. 

    Observe that the presentation complex $K_P$ for $P \in \mathscr F$ is contractible if and only if $P$ defines the trivial group.  Indeed, since $P$ defines a perfect group, the first homology of $K_P$ vanishes. The second homology also vanishes by considering the Euler characteristic, since $P$ is balanced. Thus $K_P$ is acyclic, and therefore contractible if and only if it is simply connected.
    
    In particular, there cannot exist an algorithm which decides whether such a complex is contractible, as such an algorithm would decide triviality in $\mathscr F$. 
\end{proof}

The dimension for undecidability here is, of course, sharp: in dimension one, a finite graph is contractible precisely when it is a tree. In dimensions $d \geq 4$, the undecidability of contractibility for finite simplicial $d$-complexes already followed from work of Novikov \cite{VKF74}; see the appendix of \cite{Tan16}. Leary also established undecidability for recursively described infinite acyclic aspherical 2-complexes \cite{IanCollatz}.

Finally, we remark that there is also a link between our results and the famous Andrews--Curtis conjecture \cite{AC65}, highlighted in \cite{Bri15, Lishak2017}. This conjecture asserts that every balanced presentation of the trivial group can be transformed into the trivial presentation via a finite number of Andrews--Curtis moves. 

Bridson \cite[Thm.~A]{Bri15} constructed, for each $k \geq 4$, a sequence of balanced $k$-generator presentations of the trivial group for which the minimum number of Andrews--Curtis moves required to trivialise them grows faster than any fixed-height tower of exponentials in the length of the presentation. Independently, Lishak \cite{Lishak2017} obtained analogous examples with just two generators and two relations. Both constructions yield presentations which satisfy the Andrews--Curtis conjecture.

Our Theorem~\ref{thm:ad-rab} implies that no recursive upper bound is possible in general, even for balanced two-relator presentations. In the following statement the length $\ell(P)$ of a presentation is defined to be the sum of the lengths of its defining relators.

\begin{alphcor}
    For every recursive function $f : \N \to \N$, there exist infinitely many balanced two-relator presentations $P$ of the trivial group which cannot be reduced to the trivial presentation by at most $f(\ell(P))$ moves. 
\end{alphcor}

\begin{proof}
    By \cite[Lem.~2.7]{Bri15}, if a presentation $P$ can be trivialised by $m$ Andrews--Curtis moves, then each generator bounds a van Kampen diagram over $P$ of area at most $2^m$. Thus, if such a recursive upper bound existed, we could decide triviality of balanced two-relator presentations by enumerating van Kampen diagrams of bounded area, contradicting Theorem~\ref{thm:ad-rab}.
\end{proof}

In particular, any proof of the Andrews–Curtis conjecture which yields a recursive upper bound on the number of moves required to trivialise a presentation in terms of its length is impossible.
We do not know whether the presentations arising from our construction satisfy the Andrews--Curtis conjecture.

\subsection{The recognition problem}

A closed connected triangulated $d$-manifold $M$ is said to be \emph{topologically recognisable} if there exists an algorithm which, given a triangulation of another closed connected $d$-manifold $N$, decides whether $N$ and $M$ are homeomorphic. 
In dimension two, one need only compute the Euler characteristic and orientability to decide homeomorphy. In dimension three, Rubinstein gave an algorithm recognising $S^3$, and Thompson later gave a simpler proof \cite{Rub95,Tho94}. More generally, geometrisation yields an algorithm which can decide whether two closed orientable $3$-manifolds are homeomorphic \cite{Kup19}. In higher dimensions, things start to break down. In dimensions $d \geq 5$, Novikov showed that even $S^d$ is unrecognisable \cite{VKF74}. From this, a connected-sum argument then gives that every closed connected triangulated $d$-manifold is unrecognisable for $d \geq 5$ \cite{CL06}. This leaves an interesting gap at the fourth dimension.

In 1958, Markov reduced triviality for a family of finitely presented groups to recognition of a fixed closed $4$-manifold \cite{markov1958insolubility}, providing an example of a topologically unrecognisable manifold in dimension four. Boone, Haken, and Po\'enaru later extended his argument to the smooth setting, providing a smoothly unrecognisable example \cite{BHP68}, where the smooth recognition problem\footnote{Note that the smooth recognition problem makes particular sense in dimension four, since a triangulation of a closed 4-manifold uniquely determines a smooth structure, while homeomorphy and diffeomorphy need not coincide for two given smooth 4-manifolds.} for a $4$-manifold $M$ asks whether a given triangulated manifold is diffeomorphic to $M$. The manifold in Markov's construction is a connected sum $X_n := \#_n(S^2\times S^2)$ for some large $n \geq 0$. This raises the natural question of how small one can take this value $n$ while preserving unrecognisability, taking the convention that $X_0 := S^4$.

Shtan'ko proved topological unrecognisability of $X_{16}$ in 2004 \cite{Sht04} and of $X_{14}$ the following year \cite{Sht05}. Chernavsky and Leksine showed more generally that $M\#X_{14}$ is unrecognisable for every closed connected triangulated $4$-manifold $M$ \cite{CL06}. Gordon proved that $X_{12}$ is unrecognisable in both categories \cite{Gor22}, and Tancer proved topological unrecognisability of $X_9$ \cite{Tan23}. Kegel, Li and Ren brought the bounds down to seven summands topologically and nine smoothly \cite{KLR26}. Gordon then reduced the smooth bound to seven \cite{Gor26}, and Ren proved unrecognisability in both categories for every $n\geq 2$ \cite{Ren26}.

Combining our Theorem~\ref{thm:ad-rab} with Freedman's proof of the 4-dimensional Poincaré conjecture in the topological category \cite{Fre82}, we obtain the following corollary, which answers Problem~4.53 of the K3 Problem List \cite{baykur2026k3} in the negative.

\begin{alphcor}\label{cor:s4-undecidable}
    Every connected closed triangulated $4$-manifold is topologically unrecognisable.
\end{alphcor}

\begin{proof}
We first argue that $S^4$ is topologically unrecognisable. Let $\mathscr F$ be the Adian--Rabin family of balanced presentations given by Theorem~\ref{thm:ad-rab}. Let $P \in \mathscr F$ be some arbitrary presentation in this family, and let $X_{{P}}$ be the boundary of a regular neighbourhood $M_{{P}}$ of the presentation $2$-complex $K_{{P}}$ embedded in $\mathbb{R}^5$ (cf.~\cite[Prop.~5]{Tan23}). Then $X_{{P}}$ is a closed orientable $4$-manifold, a triangulation of $X_{{P}}$ can be computed from ${P}$, and $\pi_1(X_{{P}}) \cong \pi_1(K_{{P}})$ since $K_{{P}}$ has codimension three. Moreover, since ${P}$ is balanced, we have $\chi(X_{{P}}) = 2\chi(K_{{P}}) = 2$. Thus, if ${P}$ presents the trivial group, then $X_{{P}}$ is simply connected and $H_2(X_{{P}}) \cong H^2(X_{{P}})$ is free of rank $\chi(X_{{P}}) - 2 = 0$. In particular, we have that $X_{{P}}$ is a homotopy $4$-sphere, and hence is homeomorphic to $S^4$ by \cite[Thm.~1.6]{Fre82}. If instead ${P}$ presents a nontrivial group, then $\pi_1(X_{{P}}) \neq 1$, and so $X_{{P}} \not\cong S^4$. It follows that $S^4$ is topologically unrecognisable.

Now, fix a connected closed triangulated 4-manifold $M$. We will show that $M$ is topologically unrecognisable using the connected-sum argument of Chernavsky--Leksine  \cite[\S4]{CL06}.
Let $N$ be another connected closed triangulated 4-manifold. 
We have $M\#N \cong M$ if and only if $N \cong S^4$. Indeed, if $M\#N \cong M$, then Grushko's theorem gives $\pi_1(N)=1$, and the connected-sum formula for Euler characteristic gives $\chi(N)=2$. Thus $N$ is a homotopy $4$-sphere and hence is homeomorphic to $S^4$ by \cite[Thm.~1.6]{Fre82}. The converse is immediate.
Since $S^4$ is topologically unrecognisable by the above, we conclude that $M$ must also be topologically unrecognisable.
\end{proof}

If the homotopy 4-spheres arising in the first half of the proof of Corollary~\ref{cor:s4-undecidable} are diffeomorphic to the standard 4-sphere, then it would follow that $S^4$ is also smoothly unrecognisable. We do not yet know whether this is true, and so the smooth recognition problem for $S^4$ remains open. 
The 4-dimensional Poincaré conjecture in the smooth category is claimed to have been recently disproven \cite{OA26}, thus a different argument would be required.
However, the following follows quickly from our results.

\begin{alphcor}
    The $4$-manifold $S^2 \times S^2$ is smoothly unrecognisable.
\end{alphcor}

\begin{proof}
    As observed in \cite[\S1.2]{KLR26}, Gordon's construction in \cite{Gor22} shows that an Adian--Rabin family of presentations with $r$ relators gives smooth unrecognisability of $\#_{r-1}(S^2 \times S^2)$. Applying this to the family obtained in Theorem~\ref{thm:ad-rab} yields the desired result.
\end{proof}

\subsection{Formalisation}

We have made available an accompanying Lean~4 formalisation of the main algebraic result of this paper, namely Theorem~\ref{thm:main-tech}--- that is, the Magic Word Theorem---at
$$
\texttt{\url{https://github.com/jpmacmanus/magic-word-theorem}}.
$$
The formalisation includes the assertion of effectivity. In particular, the construction of the magic word is implemented as a function on finite lists of signed letters, and the conclusions of the theorem are verified for the output of this function.

The formalised proof follows the same three-stage argument as the proof presented here. The principal difference is that, in place of the embedding theorems invoked in Section~4.1, we give a self-contained construction which effectively embeds any finitely presented group into the derived subgroup of a two-generator group with seventeen defining relators. This also renders the preliminary embedding in Section~6.4 unnecessary. A separate account of this construction is included in the repository.

The formalisation uses Mathlib and requires no axioms beyond the standard axioms of Lean. For the convenience of the reader, the statement of the Magic Word Theorem is given explicitly in the file \texttt{Referee.lean}, using only Mathlib definitions apart from the function constructing the magic word.

\subsection{AI declaration}

The construction presented which proves the main results of this paper was discovered through several long-running conversations with various large-language models, spanning several months. 

The accompanying Lean formalisation was generated by an LLM.
We have verified by hand that the Lean statement of Theorem~\ref{thm:main-tech} matches the natural language statement. 

This paper itself is hand-written, with AI being used to check and correct mistakes, and to help revise and refine certain arguments.
We have made every effort to present our construction in a form which is followable by a human mathematician, and to give fair attribution to all of the ideas present.
We take full responsibility for the mathematical content within.

\subsection{Acknowledgements}

We have benefitted from helpful correspondence with Tudur Lewis, Marco Linton, and Qiuyu Ren.
This work was supported by the Heilbronn Institute for Mathematical Research.
Both authors are supported by the Additional Funding Programme for Mathematical Sciences, delivered by EPSRC (EP/V521917/1).

\section{Preliminaries and outline}\label{sec:overview}

\subsection{Notation and terminology}

Throughout this paper, we use the conventions
$$
    x^y:=y^{-1}xy,\qquad [x,y]:=x^{-1}y^{-1}xy,\qquad
    H':=[H,H],\qquad H'':=[H',H'].
$$
We write $\langle\!\langle S\rangle\!\rangle_H$ for the normal closure of a subset $S$ of a group $H$. We generally write group actions on the right, using exponential notation, so that $(x^g)^h=x^{gh}$. Indexed products are taken in increasing order of indices, so that $\prod_{i=1}^n g_i:=g_1\cdots g_n$.

Given a set $S$ of formal symbols, we write $F(S)$ for the free group on $S$, abbreviating $F(\{a,b,\ldots\})$ to $F(a,b,\ldots)$. We refer to elements of free groups as words. Given a word $U=U(x,y)\in F(x,y)$ and elements $a,b$ of a group $G$, we write $U(a,b)$ for the image of $U$ under the homomorphism $F(x,y)\to G$ taking $x\mapsto a$ and $y\mapsto b$ respectively. We will often denote the resulting group element by the corresponding lowercase letter $u$.

We will frequently identify a group with its defining presentation, writing $G=\langle S\mid R\rangle$. Given $W\in F(S)$, we write $W=_G1$ if $W$ represents the identity in $G$, and denote the order of its image in $G$ by $\operatorname{ord}_G(W)$. Whenever there is no risk of confusion, we use the same notation for elements of a group and their images in a quotient, and likewise for automorphisms and the automorphisms they induce on quotients.

A surjective homomorphism $\alpha\colon\widetilde G\twoheadrightarrow G$ is called a \emph{central extension} of $G$ if $\ker\alpha\leq Z(\widetilde G)$. In this case we also say that $G$ is a \emph{central quotient} of $\widetilde G$. By saying that $H$ contains a central extension of $G$, we mean that some subgroup $L\le H$ admits an epimorphism $\alpha\colon L\twoheadrightarrow G$ with $\ker\alpha\le Z(L)$. Note that, for every $B\le G$, the restriction of $\alpha$ to $\alpha^{-1}(B)$ is then also a central extension of $B$.

\subsection{The Magic Word Theorem}\label{sec:MWT}

We now describe the main construction of this paper, from which Theorems~\ref{thm:univ-2-rel} and~\ref{thm:ad-rab} are deduced. We have dubbed this construction the \emph{Magic Word Theorem}, for reasons which will become clear momentarily. First, consider the following presentations, which we may sometimes refer to as \emph{parser presentations} for reasons which will become self-evident.

\newcommand{\MagicWordDefinitionText}{%
    Let $p:=487$ and $\varepsilon\in\{1,-1\}$. For $W\in F(a,b)$ put
    $$
        \mathcal G^\varepsilon(W):=
        \langle a,b\mid (a^{p+1})^b=a^{\varepsilon p},\ [W,b]=1\rangle.
    $$
    We write $\mathcal G^+(W)$ and $\mathcal G^-(W)$ for $\mathcal G^1(W)$ and $\mathcal G^{-1}(W)$ respectively.%
}

\newcommand{\MagicWordTheoremText}[1]{%
    Given a finite presentation $G=\langle S\mid\mathcal R\rangle$ and a word $W\in F(S)$, one can effectively construct a word $W_\ast\in F(a,b)'$ such that, for each $\varepsilon\in\{1,-1\}$, the following hold.
    \begin{enumerate}
        \item If $W=_G1$, then $W_\ast=1$ in $\mathcal G^\varepsilon(W_\ast)$.
        \item#1 If $W\ne_G1$, then $\mathcal G^\varepsilon(W_\ast)$ contains a central extension of $G$ and $W_\ast$ has order at least $p$ in $\mathcal G^\varepsilon(W_\ast)$.
    \end{enumerate}%
}

\begingroup
\theoremstyle{definition}
\newtheorem*{mwtpreviewdef}{Definition~\ref{def:ad-rab-presentations}}
\theoremstyle{plain}
\newtheorem*{mwtpreviewthm}{Theorem~\ref{thm:main-tech}}
\begin{mwtpreviewdef}
    \MagicWordDefinitionText
\end{mwtpreviewdef}

This choice $p = 487$ is very deliberate; see Remark~\ref{rem:prime} below.

We will prove the following statement. Intuitively, this theorem says that, given a finitely presented group $G = \langle S \mid \mathcal R\rangle$ and a word $W$ in its generators, one can `encode' the properties of $G$ and $W$ inside of $G$ in just a single word---the `magic word'---which is denoted $W_\ast$. The magic word can then be `parsed' by the presentation $\mathcal G^\varepsilon(W_\ast)$, recovering the information. More precisely, consider the following statement.

\begin{mwtpreviewthm}[The Magic Word Theorem]
    \MagicWordTheoremText{}
\end{mwtpreviewthm}
\endgroup

The proof of the \MWT{} will take up the next four sections of this paper. 
The reader who is interested in first seeing the applications of this theorem may now skip to Section~\ref{sec:applications}. The negative-signed group is used to prove Theorem~\ref{thm:univ-2-rel}, as it admits a two-relator semigroup presentation for every input. For Theorem~\ref{thm:ad-rab} we will instead use the positive-signed group. To form the Adian--Rabin family from these groups, we will need to modify them slightly. In particular, we will adjoin a cube root $c$ of $b$, and impose the extra relation $(W_\ast c)^2 = b$, forming a new group $\mathcal P(W_\ast)$. If $W = 1$, the group $\mathcal P(W_\ast)$ collapses to the trivial group. Otherwise, the bound on the order of $W_\ast$ in $\mathcal G^+(W_\ast)$ will allow us to make use of a hyperbolic $(2,3,n)$-triangle group to show that $\mathcal P(W_\ast)$ is non-trivial. 

\begin{remark}
We highlight that the groups $\mathcal G^\varepsilon(W)$ are one-relator quotients of a Baumslag--Solitar group $BS(p+1,\varepsilon p)$.
The existence of a universal quotient of such a group already follows from its SQ-universality, which is due to Edjvet \cite[Lem.~1.4.3]{Edj84}; see \cite[p.~768]{BK16}.  Our construction gives such a universal quotient by adding just a single commutator relator.
\end{remark}

\subsection{Outline of the proof}\label{subsec:readers-guide}

We now briefly outline the key steps of the proof of the \MWT{}. It is broken down into essentially three stages, Stages I--III, with the first two proving weaker variants of our desired theorem but with different parser presentations. More concretely we proceed by proving:
\begin{align*}
    \text{Clever Word Theorem (\ref{thm:clever-word})} &\implies \text{Uncanny Word Theorem (\ref{thm:uncanny-word})} \\
    &\implies \text{\MWT{}}.
\end{align*}
The sequel to each stage takes as input the weaker theorem from the previous stage, and improves upon the form of the presentation, as detailed in the following table.
$$
    \begin{array}{c|c|c|c|c}
        \text{Stage} & \text{Word} & \text{Group} & \text{Generators} & \text{Relators} \\ \hline
        & & & & \\[-1em]
        \text{I} & \text{Clever } W_1 & \mathcal G_1(W_1) & p^2 & >p^2 \\
        \text{II} & \text{Uncanny } W_2 & \mathcal G_2(W_2) & 2 & 9 \\
        \text{III} & \text{Magic } W_\ast & \mathcal G^\varepsilon(W_\ast) & 2 & 2 
    \end{array}
$$
Before we begin Stage~I, we will  first provide a couple of helpful constructions in Section~\ref{sec:four-words}. 

For a first reading we suggest going straight to Definition~\ref{def:clever-group} and Theorem~\ref{thm:clever-word}, followed by Definition~\ref{def:uncanny-group} and Theorem~\ref{thm:uncanny-word}. One can then read Section~\ref{sec:magic} in full, since its proof uses only the latter definition and theorem from the preceding stages.

\section{Four words in two letters}\label{sec:four-words}

Before we can prove our first variant of the Magic Word Theorem, we will prove some results which motivate how a single word can somehow encode both the algebraic structure of a finitely presented group and detect the triviality of a word in its generators, in a form which can be `read-off' in another group.

More precisely, we shall find four fixed words $C_1,\ldots,C_4\in F(x,y)$ with the following property: given $B=\langle b_1,b_2\rangle$  a two-generator group, there will exist an overgroup $\langle x,y\rangle$ of $B$ in which $C_1(x,y)=b_1$, $C_2(x,y)=b_2$ and
$$
    [[W(C_1,C_2),C_3],C_4](x,y)=
    \begin{cases}
        1 & \text{if } W=_B1,\\
        z & \text{if } W\ne_B1
    \end{cases}
$$
for every $W\in F(b_1,b_2)$, where $z$ is a central element of order $p=487$. Thus the same pair $x$, $y$ will serve both to recover $B$ and to detect the triviality of every word in its generators.

We first construct the two elements to be represented by $C_3$ and $C_4$. Compare the following with Coudron and Slofstra~\cite[Def.~5 and Lem.~6]{coudron2019complexity}, who  use a double commutator to encode the triviality of a given word in that of a central element of order dividing two. The following construction works simultaneously for all words.

\begin{proposition}\label{lem:input-test}
    Let $B$ be a group and $p$ a prime. There is an overgroup $H$ of $B$ containing elements $v_1,v_2$ such that $z :=[v_1,v_2]$ is central of order $p$ and
    $$
        [[w,v_1],v_2]=z\qquad\text{for every }w\in B\setminus\{1\}.
    $$
\end{proposition}

\begin{proof}
    Let $E$ be the $\mathbb F_p$-vector space with basis $z$ and $e_b$ for $b\in B$. The group $B$ acts faithfully on $E$ by $e_b^w:=e_{bw}$ and $z^w:=z$. Let $v_2$ be the linear automorphism taking $e_1$ to $e_1+z$ and fixing every other basis element. Put $H:=E\rtimes\langle B,v_2\rangle$ and $v_1:=e_1$. Then $z$ is central of order $p$ and, writing $E$ additively,
    $$
        [u,v_2]=-u+u^{v_2}=\lambda(u)z,
    $$
    where $\lambda(u)$ is the coefficient of $e_1$ in $u$. In particular $[v_1,v_2]=z$. For $w\in B$ we have $[w,v_1]=(v_1^{-1})^wv_1=e_1-e_w$, whose $e_1$-coefficient is $1$ precisely when $w\ne1$.
\end{proof}

The overgroup $H$ is an instance of the \emph{crown product} of B.~H.~Neumann~\cite[\S8]{neumann1956ascending}. Indeed, it is obtained from the restricted wreath product of $\mathrm{UT}_3(\mathbb F_p)$ by $B$ upon identifying the centres of the base factors. Compare also the proof of~\cite[Lem.~8.1]{neumann1956ascending}. Notice that $B\cap\langle z\rangle=1$, since no nontrivial element of $B$ commutes with $v_1$.

We now fix $p:=487$. The next proposition constructs our desired fixed words $C_i$. In Stage~I the same four words will occur with their arguments interchanged, simultaneously inverted, or both. We want them to vanish at each of these other three pairs, and so this proposition also asserts these additional properties.

\begin{proposition}\label{prop:asymmetric-coding}
    There exist four explicit words $C_1,\ldots,C_4\in\langle x^2,y^2\rangle''\leq F(x,y)$ with the following property: 
    
    For every group $H$ and every $h_1,\ldots,h_4\in H$ there is an overgroup $G$ of $H$ with $Z(H)\leq Z(G)$ and a pair $x,y\in G$ of elements of order $p$ such that, for $1\leq i\leq4$,
    $$
        C_i(x,y)=h_i,\qquad C_i(y,x)=C_i(x^{-1},y^{-1})=C_i(y^{-1},x^{-1})=1.
    $$
\end{proposition}

\begin{proof}
    We use two successive wreath products. A similar construction appears in the work of B.~H.~Neumann and H.~Neumann~\cite[\S4]{NN59}. In each wreath product we embed the original group as the subgroup of constant functions. A constant function taking values in the centre commutes with the whole base group and is fixed by every shift, so both embeddings preserve centrality.

    The first wreath product lets us recover $h_i$ by a commutator which vanishes when we reverse the roles of its two arguments. Form the unrestricted wreath product $J:=H^{\mathbb Z}\rtimes\langle s\rangle$, where $s$ has infinite order and $f^s(j):=f(j-1)$. Put
    $$
        f_i(j):=h_i^{j(j+1)/2}.
    $$
    Then $[f_i,s](j)=h_i^{-j}$, whereas $[s,f_i]$ and $f_i$ both take values in $\langle h_i\rangle$. Hence
    $$
        [[f_i,s],s]=h_i,\qquad [[s,f_i],f_i]=1.
    $$

    Now form $G:=J^{\mathbb Z/p\mathbb Z}\rtimes\langle u\rangle$, where $u$ has order $p$ and acts by the same shift. We shall choose a conjugate $v$ of $u^2$ and shifts $r_i$ so that the supports of $k:=[u,v]$ and $k^{u^{r_i}}$ can meet only at $r_i$, where their values are $f_i$ and $s$ respectively. The word
    $$
        V_i(u,v):=[[k,k^{u^{r_i}}],k^{u^{r_i}}]
    $$
    will then have value $h_i$ at that point and be trivial elsewhere. 
    Replacing $(u,v)$ by $(u^{-1},v^{-1})$ reverses the roles of $f_i$ and $s$ up to a common shift. For $(v,u)$ and $(v^{-1},u^{-1})$ the relative shifts are $2r_i$ and $-2r_i$, respectively. We shall choose the $r_i$ so that in each of these last two cases the two supports are disjoint.

    To see how to choose $v$, write $v:=b^{-1}u^2b$ for a base element $b$ and put $\ell:=(b^{u^2})^{-1}b$. Then
    $$
        v=u^2\ell,\qquad k=(\ell^u)^{-1}\ell.
    $$
    Provided the blocks $a+\{0,1,2,3\}$ for $a$ in the support of $b$ are disjoint, each entry $b(a)=d$ gives
    $$
        \big(k(a),k(a+1),k(a+2),k(a+3)\big)=(d,d^{-1},d^{-1},d).
    $$
    Put
    $$
        (r_1,r_2,r_3,r_4):=(35,43,51,59),\qquad b(0):=s,\qquad b(r_i-3):=f_i,
    $$
    and take $b$ to be trivial elsewhere. The five blocks start at the points of $A:=\{0,32,40,48,56\}$, so they are disjoint. In particular $k(0)=s$ and $k(r_i)=f_i$. Also $\ell$ and $\ell^u$ are supported on the disjoint sets $A+\{0,2\}$ and $A+\{1,3\}$ respectively, so $[k,\ell]=1$.

    Write $D:=A+\{0,1,2,3\}$. For each $r=r_i$ we have
    $$
        D\cap(D+r)=\{r\},\qquad D\cap(D+2r)=D\cap(D-2r)=\varnothing.
    $$
    Indeed, the first block of $D+r$ starts at the last point of a block of $D$, and $32+r$ and $2r$ both exceed $\max D=59$. No reduction modulo $p$ is needed for the positive shifts since $59+2r<p$. The last equality follows by translation.

    Fix $i$ and put $r:=r_i$ and $k_r:=k^{u^r}$. Since $k$ is supported on $D$, the only possible nontrivial entry of $V_i(u,v)$ is at $r$, where its value is $[[f_i,s],s]=h_i$. For the inverted pair, $uv=u^3\ell$ and $[k,\ell]=1$ give
    $$
        [u^{-1},v^{-1}]=(uv)k(uv)^{-1}=k^{u^{-3}},\qquad
        V_i(u^{-1},v^{-1})^{u^{r+3}}=[[k_r,k],k].
    $$
    The right-hand side is supported on $\{r\}$, where its value is $[[s,f_i],f_i]=1$. Thus $V_i(u^{-1},v^{-1})=1$. Finally $[v,u]$ and $[v^{-1},u^{-1}]$ are supported on translates of $D$. Conjugation by $v^{\pm r}$ shifts supports by $\pm2r$, so the disjointness above gives $V_i(v,u)=V_i(v^{-1},u^{-1})=1$.

    Take $x\in\langle u\rangle$ and $y\in\langle v\rangle$ with $x^2=u$ and $y^2=v$, which is possible since $p$ is odd. Finally, define
    $$
        C_i(x,y):=\prod_{j=0}^{p-1}V_i(x^2,y^2)^{x^{2j}}.
    $$
    Regarding $u,v$ as free generators, both $[u,v]$ and its conjugate by $u^{r_i}$ lie in $F(u,v)'$. Thus $V_i\in F(u,v)''$, so $C_i\in\langle x^2,y^2\rangle''$.
    At the chosen pair the factors are supported on the successive points $r_i+j$ with value $h_i$ there. Their product is the constant function with value $h_i$. At each of the other three pairs every factor is trivial.
\end{proof}

To obtain the overgroup promised at the beginning of this section, apply Proposition~\ref{prop:asymmetric-coding} to $b_1,b_2,v_1,v_2$ in the group $H$ of Proposition~\ref{lem:input-test}. The subgroup generated by the resulting pair $x,y$ contains $B$, $v_1$ and $v_2$, and $z=[v_1,v_2]$ remains central there. In particular, if $R$ is any relation of $B$, then $R(C_1,C_2)$ vanishes at $(x,y)$, whereas the double commutator has the prescribed value.

\section{Stage I. A clever word in many letters}\label{sec:clever}

In this section we prove our first precursor to the Magic Word Theorem, dubbed the \emph{Clever Word Theorem}. For this version, the parsing presentation is fairly large, given in the form set out by the next definition.

\begin{definition}\label{def:clever-group}
    Let $p:=487$, $I:=\mathbb Z/p^2\mathbb Z$ and $F_I:=F(z_i\mid i\in I)$. Also, let $\Gamma\leq\operatorname{Aut}(F_I)$ be generated by the substitutions
    $$
        z_i\longmapsto z_{i+1},\qquad z_i\longmapsto z_{2i},\qquad z_i\longmapsto z_{-i}^{-1}.
    $$
    For $W\in F_I$ put
    $$
        \mathcal G_1(W):=\left\langle z_i\ (i\in I)\ \middle|\,
        \begin{array}{c}
            W^p=1,\quad [W,z_i]=1\quad(i\in I),\\
            \gamma(W)=W\quad(\gamma\in\Gamma)
        \end{array}
        \right\rangle.
    $$
\end{definition}

We may now state the Clever Word Theorem.

\begin{theorem}[The Clever Word Theorem]\label{thm:clever-word}
    Given a finitely presented group $G=\langle S\mid\mathcal R\rangle$ and a word $W\in F(S)$, one can effectively construct a word $W_1\in F_I'$ such that the following hold:
    \begin{enumerate}
        \item If $W=_G1$, then $W_1=1$ in $\mathcal G_1(W_1)$.
        \item If $W\ne_G1$, then $\mathcal G_1(W_1)$ contains a central extension of $G$ and $W_1$ has order $p$ in $\mathcal G_1(W_1)$.
    \end{enumerate}
\end{theorem}

The conclusions are those of the Magic Word Theorem~(\ref{thm:main-tech}), with the order determined exactly in the second case. One could interpret this theorem as a `proof of concept' that it is indeed possible to encode both the algebraic structure of the input group and detect the triviality of a given word in said group using just a single word, which is read by the parser presentation. The later stages will take the specific form of this first parser presentation and improve upon it. This first stage is, practically speaking, the most technical step in our construction.

Here we allow ourselves $p^2$ generators and enough relations to insist that the clever word be central and fixed by every element of $\Gamma$. The group $\Gamma$ is finite since it permutes the letters and their inverses, and  action descends to $\mathcal G_1(W)$, since there all the words $\gamma(W)$ represent the same central element of order dividing $p$.

We first embed $G$ in a two-generator group $B$ given by at most $26$ defining relators. For each relator of $B$ we form three words. Fix a primitive cube root of unity modulo $p^2$. To each of the resulting words we assign a distinct orbit of length three under multiplication by this root.
For the double commutator of Section~\ref{sec:four-words} we use just one position in such an orbit. If the double commutator vanishes, the resulting symmetry will force $W_1=1$. If the input word is nontrivial, the exceptional position will enable us to show that $W_1$ has order $p$.

This use of affine permutations of the indices to isolate individual relators is due to Ren~\cite[Prop.~5.1 and \S6.1]{Ren26}. Ren places the relators in distinct factors of a direct product of free groups, one factor for each residue class modulo $p$. Here we must first arrange that letters from different residue classes commute modulo the centre.

\subsection{The input presentation}

Let $G$ and $W$ be as in Theorem~\ref{thm:clever-word}. The construction of Boone and Collins~\cite{boone1974embeddings}, as detailed by Chiodo and Hill~\cite[Thm.~9.1]{chiodo2016preserving}, effectively embeds $G$ in a group with eight generators and $26$ defining relators. The construction of Higman, Neumann and Neumann~\cite[Thm.~IV]{HigmanNeumannNeumann1949} then reduces the number of generators to two without increasing the number of relators. We thus obtain an effective embedding
$$
    \eta\colon G\hookrightarrow B:=\langle b_1,b_2\mid R_1,\ldots,R_r\rangle,\qquad r\leq26,
$$
given by words in $b_1,b_2$ on the generators of $G$. Substituting these words into $W$ gives a word $\widetilde W$ representing $\eta(W)$. It suffices to prove the Clever Word Theorem for the input $B$ and $\widetilde W$, since $\widetilde W=_B1$ if and only if $W=_G1$ and a central extension of $B$ restricts to one of $\eta(G)$. Indeed, it will be convenient for us to fix in advance the form of the input presentation like this. 

Using the four words of Proposition~\ref{prop:asymmetric-coding}, put
$$
    S_i:=R_i(C_1,C_2)\quad(1\leq i\leq r),\qquad
    T_\ast:=[[\widetilde W(C_1,C_2),C_3],C_4].
$$
By the construction in Section~\ref{sec:four-words} we can make all the $S_i$ vanish at a pair $(x,y)$ in an overgroup of $B$, whilst $T_\ast(x,y)$ is nontrivial precisely when $\widetilde W\ne_B1$. We shall combine these words into $W_1$.

We reserve the pair of indices $(0,p)$ for recovering the two generators of $B$. Put
$$
    K_1:=C_1(z_0^{-1},z_p^{-1}),\qquad K_2:=C_2(z_0^{-1},z_p^{-1}).
$$
We shall show that the images of the $R_i(K_1,K_2)$ in $\mathcal G_1(W_1)$ are central in $\langle K_1,K_2\rangle$ for every choice of $\widetilde W$. If $\widetilde W=_B1$, then $W_1$ is trivial in $\mathcal G_1(W_1)$. Otherwise $W_1$ has order $p$ there and $K_j\mapsto b_j$ induces an epimorphism $\langle K_1,K_2\rangle\twoheadrightarrow B$.

\subsection{Constructing the clever word}

Put $g:=2^{-1}\in I$ and write
$$
    \tau(z_i):=z_{i+1},\qquad \sigma(z_i):=z_{gi},\qquad \iota(z_i):=z_{-i}^{-1}.
$$
These generate $\Gamma$, since $\sigma$ is the inverse of the second substitution in Definition~\ref{def:clever-group}. Write $\bar a$ for the reduction of $a\in I$ modulo $p$ and put $\omega:=g^{81p}$.

\begin{lemma}\label{word:arithmetic}
    The orders of $\bar g$ and $g$ are $243$ and $243p$ respectively. The group $\langle g\rangle$ consists of the units whose residues are squares in $\mathbb F_p^\times$, and the remaining units form $-\langle g\rangle$. Both $\omega$ and $\bar\omega$ have order three.
\end{lemma}

\begin{proof}
    Repeated squaring gives
    $$
        2^{81}\equiv254\pmod p,\qquad 2^{243}\equiv1+286p\pmod{p^2}.
    $$
    Since $243=3^5$, the order of $2$ modulo $p$ is $243$. Moreover, $2^{243m}\equiv1+286mp\pmod{p^2}$, so the order modulo $p^2$ is $243p$. The same orders apply to $g$.

    The subgroup $\langle\bar g\rangle$ has index two in $\mathbb F_p^\times$, so it consists of the nonzero squares. Its preimage in $I^\times$ has order $243p$ and hence equals $\langle g\rangle$. Since $-1$ has order two, it lies outside this subgroup. Finally, $\omega$ has order three and the kernel of reduction modulo $p$ has order $p$, so $\bar\omega$ also has order three.
\end{proof}

To make letters in distinct residue classes commute modulo the centre, it suffices to make $A:=[z_1^{-1},z_0]$ central. Indeed, if $\bar i\ne\bar j$ then $i-j=\pm g^m$, so powers of $\sigma$ and $\tau$ carry $(1,0)$ to $(i,j)$ or $(j,i)$.

We shall take $W_1:=AD$, where $D$ encodes the relators and the input word. Only the product $AD$ is required to be central in $\mathcal G_1(W_1)$. To separate the two factors we shall build $D$ out of the words
$$
    N_j:=z_j^{-1}z_0z_{-j}^{-1}\qquad(j\in I).
$$
Notice that $\iota(N_j)=N_j^{-1}$ and $\sigma(N_j)=N_{gj}$.

\begin{lemma}\label{pos:drift-lemma}
    Suppose $D\in\langle N_j\mid j\in\langle g\rangle\rangle'$ and $\iota(D)=D^{-1}$. In $\mathcal G_1(AD)$ the image of $D$ is central and $[z_i,z_j]$ is central whenever $\bar i\ne\bar j$. If $\sigma^{81p}$ fixes the image of $D$, then $AD=1$ in $\mathcal G_1(AD)$.
\end{lemma}

\begin{proof}
    Write $a,d,v,n_j$ for the images of $A,D,AD,N_j$ respectively. Since $\tau\circ\iota$ interchanges $z_1^{-1}$ and $z_0$, we have
    $$
        v=ad=\tau(\iota(v))=a^{-1}\tau(d)^{-1}.
    $$
    As $v$ is central and fixed by $\tau$, this gives
    $$
        \tau(d)=dv^{-2},\qquad \tau(a)=av^2.
    $$
    Write $x:=z_0$, $y:=z_{-1}$ and $w:=z_1^{-1}$. Then $n_1=wxy^{-1}$ and $a=\tau^{-1}(a)v^2=xy^{-1}x^{-1}yv^2$. This explains the choice of $N_1$, since
    $$
        [n_1,x]=yx^{-1}[w,x]y^{-1}x=yx^{-1}ay^{-1}x=v^2.
    $$
    Applying powers of $\sigma$ gives $[n_j,x]=v^2$ for all $j\in\langle g\rangle$. Thus conjugation by $x$ multiplies each of these generators by a central factor and fixes the derived subgroup of $\langle n_j\mid j\in\langle g\rangle\rangle$ pointwise. In particular $[d,z_0]=1$. Applying $\tau^i$ gives $[dv^{-2i},z_i]=1$, so $d$ is central. Hence $a=vd^{-1}$ is central, giving the assertion about $[z_i,z_j]$ as above.

    Finally, suppose $\sigma^{81p}(d)=d$. On indices $\sigma^{81p}$ acts by multiplication by $\omega$, so
    $$
        dv^{-2}=\sigma^{81p}(\tau(d))=\tau^\omega(\sigma^{81p}(d))=dv^{-2\omega}.
    $$
    Since $\bar\omega\ne1$ and $v^p=1$, we obtain $v=1$.
\end{proof}

Taking $D:=D_+\iota(D_+)^{-1}$ ensures that $\iota(D)=D^{-1}$. To arrange that $\sigma^{81p}$ fixes the image of $D$ when $\widetilde W=_B1$, we shall put each contribution from a defining relator in an orbit of length three under multiplication by $\omega$. We shall include just one copy of $T_\ast$ in $D_+$. Once the contributions commute, only the input word can break this symmetry.

For $u\in\langle g\rangle$ and $P\in F(x,y)$ put
$$
    e(u):=(u,(1+p)u),\qquad P[u]:=P(N_u,N_{(1+p)u}).
$$
The two entries of $e(u)$ differ by $pu$ and hence have the same residue. Multiplication by $u^{-1}$ followed by translation by $-1$ takes this pair to $(0,p)$.

Which words should we put in these positions? 
For each factor $P[u]$ of $D_+$ we shall collect the terms of residue $\bar u$ coming from $P[u]$ and $\iota(P[u])^{-1}$. We shall show that their product is central in $\mathcal G_1(W_1)$. Carrying $e(u)$ to $(0,p)$ will then give $P(x,y)=P(x^{-1},y^{-1})$ modulo the centre of this group, where $x:=z_0^{-1}$ and $y:=z_p^{-1}$.
Taking $P=S_i$ and $P=S_i^x$ gives $S_i(x,y)^x=S_i(x,y)^{x^{-1}}$ modulo the centre. Thus $S_i(x,y)$ will commute with $x^2$ modulo the centre. Including $S_i^y$ gives the same conclusion for $y^2$.

\begin{construction}\label{con:clever-word}\label{const:stage-two}\label{con:stage-two}
    For $1\leq i\leq r$ put $(T_{3i-2},T_{3i-1},T_{3i}) := (S_i,S_i^x,S_i^y)$. Define
    $$
        D_+:=\left(\prod_{j=1}^{3r} T_j[g^j]\,T_j[g^j\omega]\,T_j[g^j\omega^2]\right)T_\ast[1].
    $$
    Finally, put
    $$
        D:=D_+\iota(D_+)^{-1},\qquad W_1:=[z_1^{-1},z_0]D.
    $$
    Each $C_i$ lies in $F(x,y)''$, so $D\in F_I''$ and $W_1\in F_I'$.
\end{construction}

The following property of the indices accounts for the bound we have imposed on the number of defining relators of $B$ in this stage.

\begin{lemma}\label{lem:signed-pairs}
    Put $\mathcal U := \{1\}\cup\{g^j\omega^k\mid 1\leq j\leq3r,\ 0\leq k\leq2\}$. Both entries of $e(u)$ belong to $\langle g\rangle$ for every $u\in\mathcal U$. Moreover the map
    $$
        \mathcal U\times\{1,-1\}\longrightarrow\mathbb F_p^\times,\qquad
        (u,\delta)\longmapsto\delta\bar u
    $$
    is injective. Thus each of the $2(9r+1)$ signed pairs $\delta e(u)$ occupies a different residue class modulo $p$.
\end{lemma}

\begin{proof}
    The first assertion follows from $1+p\in\langle g\rangle$ by Lemma~\ref{word:arithmetic}. The quotient $\langle\bar g\rangle/\langle\bar\omega\rangle$ is cyclic of order $243/3=81$. Since $3r+1\leq79\leq81$, the powers $\bar g^j$ for $0\leq j\leq3r$ represent distinct cosets. Each $j\geq1$ contributes all three elements of its coset and $e(1)$ contributes the residue $1$. These residues are all squares, whilst their negatives are nonsquares.
\end{proof}

\subsection{Separating the defining relations}

The two properties of the words $C_j$ which we need here are that they lie in $F(x,y)''$ and in $\langle x^2,y^2\rangle'$. The former will allow us to separate the residue classes, and the latter to recover the defining relators of $B$ up to central elements.

We shall repeatedly use the observation that if $H_i,H_j\leq G$ and $[H_i,H_j]\leq Z(G)$, then $[H_i',H_j]=1$. Indeed, conjugation by an element of $H_j$ multiplies each element of $H_i$ by a central factor, and these factors cancel in commutators. The next lemma also follows from Golovin's description of the lower central series of a nilpotent product of groups~\cite[Ch.~II, Cor.~6.9]{golovin1950nilpotent}.

\begin{lemma}\label{lem:split-words}
    Let $H_1,\ldots,H_m\leq G$ satisfy $[H_i,H_j]\leq Z(G)$ for $i\ne j$. For $x_i,y_i\in H_i$ and $P\in F(x,y)''$ we have
    $$
        P(x_1\cdots x_m,y_1\cdots y_m)=\prod_{i=1}^m P(x_i,y_i).
    $$
\end{lemma}

\begin{proof}
    Given a word $Q$, write $Q_i:=Q(x_i,y_i)$ and $Q_\ast:=Q(x_1\cdots x_m,y_1\cdots y_m)$. The images of the $H_i$ commute pairwise in $G/Z(G)$, so $Q_\ast$ and $\prod_i Q_i$ differ by a central factor. For $Q,R\in F(x,y)'$ we therefore have
    $$
        [Q_\ast,R_\ast]=\left[\prod_i Q_i,\prod_i R_i\right]=\prod_i[Q_i,R_i],
    $$
    since the $H_i'$ commute pairwise. The same commutation allows us to multiply these identities, giving the result for every $P\in F(x,y)''$.
\end{proof}

For the remainder of this section, let us write $H:=\mathcal G_1(W_1)$ to ease notation. We shall separate the contributions to $D$ by collecting the factors belonging to each residue class.

\begin{lemma}\label{pos:rows}
    In $H$ we have $R_i(K_1,K_2)\in Z(\langle K_1,K_2\rangle)$ for $1\leq i\leq r$. If $\widetilde W=_B1$, then $W_1=1$ in $H$.
\end{lemma}

\begin{proof}
    Each factor $P[u]$ of $D_+$ has $P\in F(x,y)''$, since the $C_j$ lie in this subgroup. Both entries of $e(u)$ lie in $\langle g\rangle$ by Lemma~\ref{lem:signed-pairs}. Thus $D_+$ belongs to the derived subgroup of $\langle N_j\mid j\in\langle g\rangle\rangle$, which is preserved by $\iota$. As $\iota(D)=D^{-1}$, Lemma~\ref{pos:drift-lemma} gives $D\in Z(H)$ and $[H_c,H_b]\leq Z(H)$ for $c\ne b$, where
    $$
        H_c := \langle z_i\mid\bar i=c\rangle\qquad(c\in\mathbb F_p).
    $$

    For $u\in\mathcal U$ let $P[u]$ denote the unique factor of $D_+$ indexed by $u$ and write $(k,l) := e(u)$. The arguments of $P$ in $P[u]$ are
    $$
        z_k^{-1}z_0z_{-k}^{-1}\qquad\text{and}\qquad z_l^{-1}z_0z_{-l}^{-1}.
    $$
    The three positions correspond to the distinct residues $\bar u,0,-\bar u$. By Lemma~\ref{lem:split-words}, we have that
    $$
        P[u]=P(z_k^{-1},z_l^{-1})\,P(z_{-k}^{-1},z_{-l}^{-1}),
    $$
    since $P(z_0,z_0)=1$. The same calculation for $\iota(P[u])$ replaces $P(x,y)$ by $P(x^{-1},y^{-1})$.

    Put $q_u := P(z_k^{-1},z_l^{-1})P(z_k,z_l)^{-1}$. The contribution to $D$ from $e(u)$ is $q_u$, and that from $-e(u)$ is $\iota(q_u)^{-1}$. Indeed, the factors from a signed pair of residue $c$ lie in $H_c'$, and distinct signed pairs have distinct residues by Lemma~\ref{lem:signed-pairs}. We can therefore collect the factors for each pair, giving
    $$
        D=\prod_{u\in\mathcal U}\big(q_u\,\iota(q_u)^{-1}\big),
    $$
    where the product can be taken in any order.

    Fix one of the individual factors $q_u$ or $\iota(q_u)^{-1}$, and let $c$ be its associated residue. Every other factor belongs to some $H_b'$ with $b\ne c$ and hence centralises $H_c$. Since $D$ is central, the chosen factor also centralises $H_c$.
    It centralises every other $H_b$ since $[H_c',H_b]=1$ for $b\ne c$. In particular each $q_u$ is central in $H$.

    Put $x:=z_0^{-1}$, $y:=z_p^{-1}$ and $L:=\langle x^2,y^2\rangle$. The map $i\mapsto u^{-1}i-1$ is induced by powers of $\sigma$ and $\tau$ and takes $e(u)$ to $(0,p)$. Applying the corresponding automorphism to $q_u$ gives
    $$
        P(x,y)=P(x^{-1},y^{-1})\quad\text{in }H/Z(H).
    $$
    Taking $P=S_i,S_i^x,S_i^y$ in turn and writing $s_i:=S_i(x,y)$ and $t_i:=S_i(x^{-1},y^{-1})$, we obtain in this quotient
    $$
        s_i=t_i,\qquad s_i^x=t_i^{x^{-1}},\qquad s_i^y=t_i^{y^{-1}}.
    $$
    Hence $s_i^{x^2}=s_i^{y^2}=s_i$ and likewise for $t_i$. Thus $s_i,t_i$ centralise $L$ modulo $Z(H)$ and so centralise $L'$ in $H$. Since $K_1,K_2\in L'$ by Proposition~\ref{prop:asymmetric-coding}, this proves the assertion about $s_i=R_i(K_1,K_2)$.

    Suppose $\widetilde W=_B1$. Then $\widetilde W(K_1,K_2)$ is a product of conjugates of the $s_i$ and their inverses by elements of $\langle K_1,K_2\rangle\leq L'$. Each such conjugate centralises $L'$, which contains $C_3(x,y)$. Thus $T_\ast(x,y)=1$. Applying the same argument to $t_i$ gives $T_\ast(x^{-1},y^{-1})=1$.

    Transporting these equalities back to $e(1)$ gives $q_1=1$, so $\iota(q_1)^{-1}=1$ too. Multiplication of indices by $\omega$ permutes the remaining contributions in triples, since $\omega e(g^j\omega^k)=e(g^j\omega^{k+1})$ with $k$ read modulo three. The contributions commute, so $\sigma^{81p}(D)=D$. Lemma~\ref{pos:drift-lemma} now gives $W_1=1$.
\end{proof}

\subsection{The order of the clever word}

We return to the free group $F_I$. It will be convenient to write the action of $\Gamma$ on the right, with $P^\gamma:=\gamma(P)$ and $P^{\gamma\delta}:=(P^\gamma)^\delta$. By Lemma~\ref{word:arithmetic} the elements of $\Gamma$ are precisely the substitutions
$$
    z_i^{(a,h)}:=z_{ai+h}^{\epsilon(a)}
    \qquad(a\in I^\times,\ h\in I),
$$
where $\epsilon(a):=1$ if $\bar a$ is a square and $\epsilon(a):=-1$ otherwise. Indeed, $\tau,\sigma,\iota$ correspond to $(1,1),(g,0),(-1,0)$ respectively, and
$$
    (a,h)(d,k)=(ad,hd+k).
$$
Let $N$ be the normal closure in $F_I$ of all $W_1^\gamma$ with $\gamma\in\Gamma$. The defining relations of $H=\mathcal G_1(W_1)$ lie in $N$, so we have a natural map $H\twoheadrightarrow F_I/N$. 
When $\widetilde W\ne_B1$, we shall show that the subgroup of $F_I/N$ generated by the images of $K_1,K_2$ maps onto $B$ by $K_j\mapsto b_j$. Since $W_1$ is trivial in $F_I/N$, we need a separate argument to determine its order in $H$.
To show that $W_1$ survives in $H$ we shall construct a homomorphism from $N$ to the additive group of $\mathbb F_p$.

\begin{lemma}\label{lem:clever-character}
    Suppose $\chi\colon N\to\mathbb F_p$ is a homomorphism invariant under conjugation by $F_I$ and $\chi(W_1^\gamma)=1$ for every $\gamma\in\Gamma$. Then $W_1$ has order $p$ in $H$.
\end{lemma}

\begin{proof}
    The homomorphism $\chi$ kills $W_1^p$, each $[W_1,z_i]$ and each $W_1^\gamma W_1^{-1}$. By conjugation invariance it kills their normal closure in $F_I$. As $\chi(W_1)=1$, the image of $W_1$ in $H$ is nontrivial and hence has order $p$.
\end{proof}

For the next two lemmas assume that $\widetilde W\ne_B1$. We first use Section~\ref{sec:four-words} to recover $B$ and send all the $W_1^\gamma$ into the same central subgroup of order $p$. For a generator $z$ of such a subgroup write $\lambda_z\colon\langle z\rangle\to\mathbb F_p$ for the isomorphism with $\lambda_z(z)=1$. Write $\mathbf 1_E$ for the indicator of a condition $E$.

\begin{lemma}\label{neg:pair}
    There is an overgroup $\widehat B$ of $B$ containing $v_1,v_2$ such that $z:=[v_1,v_2]$ is central of order $p$ and $B\cap\langle z\rangle=1$. There is a homomorphism $\rho\colon F_I\to \widehat B$ with $\rho(K_j)=b_j$ for $j=1,2$ and $\rho(N)\leq\langle z\rangle$ such that, for $\gamma=(a,h)$,
    $$
        \lambda_z(\rho(W_1^\gamma))=\mathbf 1_{\{\bar a=1,\ h=-a\}}-\mathbf 1_{\{\bar a=-1,\ h=a\}}.
    $$
\end{lemma}

\begin{proof}
    Take the overgroup of $B$ given by Proposition~\ref{lem:input-test} and apply Proposition~\ref{prop:asymmetric-coding} to $(b_1,b_2,v_1,v_2)$. This gives a further overgroup $\widehat B$ in which $z$ remains central, together with elements $x,y$ satisfying
    $$
        (C_1,C_2,C_3,C_4)(x,y)=(b_1,b_2,v_1,v_2).
    $$
    We have $B\cap\langle z\rangle=1$ by the observation following Proposition~\ref{lem:input-test}. At $(x,y)$ each $T_j$ vanishes and $T_\ast$ takes the value $z$, since $\widetilde W\ne_B1$. At $(y,x),(x^{-1},y^{-1}),(y^{-1},x^{-1})$ all these words vanish.

    Put $\rho(z_0):=x^{-1}$ and $\rho(z_p):=y^{-1}$, sending all other generators to $1$. This gives $\rho(K_j)=b_j$. The two indices in $A^\gamma$ differ by a unit, so $\rho(A^\gamma)=1$.

    We say that an index $i$ occurring in $D_+$ \emph{survives} if $\rho(z_i^\gamma)\ne1$, equivalently if $ai+h\in\{0,p\}$. All surviving indices are congruent modulo $p$. By Lemma~\ref{lem:signed-pairs} they therefore lie either in $\{0\}$ or in a single signed pair $\delta e(u)$.
    If at most one index survives, each factor of $D_+^\gamma$ maps into the derived subgroup of a cyclic group and hence vanishes.

    If two indices survive, then $\rho(z_0^\gamma)=1$ and only the factor corresponding to the surviving pair can contribute. Its arguments map to one of the four ordered pairs above. Thus only $T_\ast[1]$ can contribute, and only when its arguments map to $(x,y)$.

    This requires that the affine map $i\mapsto ai+h$ take $\delta(1,1+p)$ to $(0,p)$ in that order for some $\delta\in\{1,-1\}$, and that $\epsilon(a)=1$, since both surviving letters occur with exponent $-1$ in $N_1,N_{1+p}$. The condition on the indices is
    $$
        \delta a+h=0,\qquad \delta ap=p\qquad\text{in }I.
    $$
    Thus $\bar a=\delta$ and $\epsilon(a)=\delta$. It follows that $\rho(D_+^\gamma)=z$ if $\bar a=1$ and $h=-a$, and is trivial otherwise.

    Finally, $\iota(D_+)^\gamma=D_+^{(-1,0)\gamma}=D_+^{(-a,h)}$. Since $D=D_+\iota(D_+)^{-1}$, this gives the formula for $\rho(W_1^\gamma)$. Centrality of $z$ gives $\rho(N)\leq\langle z\rangle$.
\end{proof}

For each $\gamma\in\Gamma$ consider the homomorphism $f_\gamma\colon N\to\mathbb F_p$ given by $f_\gamma(n):=\lambda_z(\rho(n^\gamma))$. Each $f_\gamma$ is invariant under conjugation by $F_I$, but no linear combination of these homomorphisms can give the required $\chi$.
Indeed, $\rho$ kills every translate of $A$ and $\iota(D)=D^{-1}$, so
$$
    \rho\big(\iota(W_1)^\gamma\big)=\rho(W_1^\gamma)^{-1}.
$$
Thus every linear combination of these homomorphisms takes opposite values on $W_1$ and $\iota(W_1)$. We shall use $A$ a second time to cancel the first term in Lemma~\ref{neg:pair}. This term occurs precisely when $a+h=0$ and $\bar h=-1$.

\begin{lemma}\label{lem:commutator-evaluation}
    With $\widehat B,v_1,v_2,z$ as in Lemma~\ref{neg:pair}, there is a homomorphism $\rho_0\colon F_I\to \widehat B$ with $\rho_0(N)\leq\langle z\rangle$ such that, for $\gamma=(a,h)$,
    $$
        \lambda_z(\rho_0(W_1^\gamma))=\mathbf 1_{\{\bar a=-1,\ h=0\}}-\mathbf 1_{\{\bar a=1,\ h=-a\}}.
    $$
\end{lemma}

\begin{proof}
    Put $\rho_0(z_0):=v_1$ and $\rho_0(z_i):=v_2$ whenever $\bar i=-1$, sending all other generators to $1$. Since $[v_1,v_2]=z$ is central, $\langle v_1,v_2\rangle'\leq\langle z\rangle$. Thus $\rho_0$ kills $F_I''$, which contains every $D^\gamma$.

    Writing $\epsilon:=\epsilon(a)$, we have
    $$
        \rho_0(A^\gamma)=[\rho_0(z_{a+h})^{-\epsilon},\rho_0(z_h)^\epsilon].
    $$
    If $h=0$ and $\bar a=-1$, this is $[v_2,v_1]^{-1}=z$. If $h=-a$ and $\bar a=1$, it is $[v_1,v_2]^{-1}=z^{-1}$. In all other cases the entries commute. Again $\rho_0(N)\leq\langle z\rangle$ by centrality.
\end{proof}

We now have all we need to conclude the proof of the Clever Word Theorem~(\ref{thm:clever-word}), and complete this first stage of our argument.

\begin{proof}[Proof of the Clever Word Theorem~(\ref{thm:clever-word})]
    Construct $B,\widetilde W$ as above and take $W_1\in F_I'$ from Construction~\ref{con:clever-word}. All these operations are effective. If $W=_G1$, then $\widetilde W=_B1$, so $W_1=1$ by Lemma~\ref{pos:rows}. Suppose $W\ne_G1$. Then $\widetilde W\ne_B1$, so we may take $\rho,\rho_0$ as above.

    Since $\rho(N)\leq\langle z\rangle$, we have homomorphisms
    $$
        \mathcal G_1(W_1)\longrightarrow F_I/N\longrightarrow \widehat B/\langle z\rangle
    $$
    taking $K_j$ to $b_j\langle z\rangle$ for $j=1,2$. As $B\cap\langle z\rangle=1$, restriction gives an epimorphism $\langle K_1,K_2\rangle\twoheadrightarrow B$. Its kernel is normally generated by the $R_i(K_1,K_2)$, which are central in this subgroup by Lemma~\ref{pos:rows}. Restricting to the preimage of $\eta(G)$ gives the required central extension of $G$.

    To prove the assertion about the order of $W_1$, put
    $$
        L(n):=\lambda_z(\rho(n))+\lambda_z(\rho_0(n)) \qquad (n\in N).
    $$
    Both summands are homomorphisms invariant under conjugation by $F_I$, since both images of $N$ lie in $\langle z\rangle\leq Z(\widehat B)$. Adding the formulae of Lemmas~\ref{neg:pair} and~\ref{lem:commutator-evaluation} gives
    $$
        L(W_1^{(a,h)})=\mathbf 1_{\{\bar a=-1\}}\big(\mathbf 1_{\{h=0\}}-\mathbf 1_{\{h=a\}}\big).
    $$
    When $\bar a=-1$, the two nonzero values as $h$ varies sum to zero. Weighting them by their positions gives $0-\bar a=1$, and translating both positions leaves this difference unchanged. Accordingly, put
    $$
        \chi(n):=\sum_{d=1}^{p-1}\sum_{k\in I}\bar k\, L(n^{(d,k)}).
    $$
    Since $\Gamma$ acts on $F_I$ preserving $N$, each translate of $L$ is again a homomorphism invariant under conjugation by $F_I$. The same holds for $\chi$.

    For $\gamma=(a,h)$ we have $\gamma(d,k)=(ad,hd+k)$. 
    Only the unique $d\in\{1,\ldots,p-1\}$ satisfying $ad\equiv-1\pmod p$ can contribute. For this $d$ the values $+1$ and $-1$ occur at $k_+:=-hd$ and $k_-:=ad-hd$ in $I$, respectively. Hence 
    $$
    \chi(W_1^\gamma)=\bar k_+-\bar k_-=-\bar a\bar d=1.
    $$
    Lemma~\ref{lem:clever-character} now gives the required order.
\end{proof}

\begin{remark}\label{rem:prime}
    We can now explain the choice of $p=487$ (see Lemmas~\ref{word:arithmetic} and~\ref{lem:signed-pairs}). The orders of $2$ modulo $p$ and $p^2$ are $243$ and $243p$ respectively. Thus $\langle g\rangle$ has index two in $I^\times$ and does not contain $-1$. Modulo $p$ we have $243/3=81$ orbits of length three among the nonzero squares. We use three orbits for each relator and reserve one more for the input word, so we need $3r+1\leq81$. The bound $r\leq26$ gives $3r+1\leq79$. We also used $p>177$ in Proposition~\ref{prop:asymmetric-coding}, and shall use $p\equiv-1\pmod4$ in Stage~III and $p>6$ in Section~\ref{sec:applications}.
\end{remark}

\section{Stage II. From many generators to two}\label{sec:uncanny}

We now move on to Stage~II of our construction. The goal of this stage is to take the parser presentation constructed in Stage~I and greatly reduce the number of generators and relators required. In particular, they are described as follows.

\begin{definition}\label{def:uncanny-group}
    Let $p:=487$ and let $\theta$ interchange the generators of $F:=F(x,y)$. Let $U\in F'$ be the fixed word of Construction~\ref{con:uncanny-word} below. For $W\in F$ put
    $$
        \mathcal G_2(W):=\left\langle x,y\ \middle|\,
        \begin{array}{c}
            x^p=y^p=W^p=1,\quad \theta(U)=U,\quad \theta(W)=W,\\
            U^p,\ U^{-2}W\in Z
        \end{array}
        \right\rangle.
    $$
    Here, $A\in Z$ abbreviates the two relations $[A,x]=[A,y]=1$.
\end{definition}

We have delayed the explicit construction of the word $U \in F'$ in the above presentation to later in this stage. We stress and assure the reader that $U$ is a fixed word depending in no way on any of the inputs. 
Our goal is now to prove the following, which we have dubbed the \emph{Uncanny Word Theorem}. 

\begin{theorem}[The Uncanny Word Theorem]\label{thm:uncanny-word}
    Given a finite presentation $G=\langle S\mid\mathcal R\rangle$ and a word $W\in F(S)$, one can effectively construct a word $W_2\in F(x,y)'$ such that the following hold.
    \begin{enumerate}
        \item If $W=_G1$, then $W_2=1$ in $\mathcal G_2(W_2)$.
        \item If $W\ne_G1$, then $\mathcal G_2(W_2)$ contains a central extension of $G$ and $W_2$ has order $p$ in $\mathcal G_2(W_2)$.
    \end{enumerate}
\end{theorem}

The conclusions of the Clever Word Theorem~(\ref{thm:clever-word}) are unchanged. We have reduced the number of generators from $p^2$ to two, as required by the Magic Word Theorem~(\ref{thm:main-tech}). There remain nine defining relations, four of which involve the uncanny word $W_2$.

The passage from the clever word to the uncanny word is by a fixed substitution $W_2:=\Phi(W_1)$. The substitution will induce a homomorphism
$$
    \mathcal G_1(W_1)\longrightarrow\mathcal G_2(W_2)
$$
which is injective whenever $W_1$ has order $p$. Thus, in the case $W\ne_G1$, we shall retain the whole group constructed in Stage~I.

\subsection{Realising the three symmetries}

Recall that $I=\mathbb Z/p^2\mathbb Z$, $F_I=F(z_i\mid i\in I)$ and $g=2^{-1}\in I$. Recall also the three free-group automorphisms
$$
    \tau(z_i)=z_{i+1},\qquad \sigma(z_i)=z_{gi},\qquad \iota(z_i)=z_{-i}^{-1}.
$$
which descend to automorphisms of $\mathcal G_1(W_1)$. Our goal in this section is to realise these three automorphisms using just a single involution plus some conjugations. 

The involution $\theta \in \Aut(F(x,y))$ exchanging $x$ and $y$ descends to $\mathcal G_2(W_2)$, since it fixes the images of $U$ and $W_2$ and hence preserves the two centrality conditions. We shall use $\theta$ to realise $\iota$ and conjugation to realise $\tau$ and $\sigma$.

We seek elements $\ell$, $t_0$, and $s$ of $\mathcal G_2(W_2)$, with $t_0^{p^2}=1$. If we send $z_i$ to $w_i:=\ell^{t_0^i}$, then $w_i^{t_0}=w_{i+1}$, as required for $\tau$.
To realise $\sigma$ and $\iota$ it suffices to arrange that
$$
    \ell^s=\ell,\qquad (t_0^2)^s=t_0,\qquad \theta(\ell)=\ell^{-1},\qquad \theta(t_0)=t_0^{-1}.
$$
Indeed, these give $w_i^s=w_{gi}$ and $\theta(w_i)=w_{-i}^{-1}$.

The idea is to obtain $s$ and $\ell$ as the product and quotient of two commuting elements interchanged by $\theta$. We choose the two elements so that their commutativity also gives the required action of $s$ on $t_0$. A similar change of variables appears in the proof of~\cite[Lem.~5.2]{Ren26}.

For this we need a pair of words interchanged by $\theta$ whose values we can prescribe independently. Put
$$
    P:=C_1(x,y)C_2(y,x),\qquad \bar P:=\theta(P).
$$
Given a group $H$ and any $a,b\in H$, Proposition~\ref{prop:asymmetric-coding} applied to $(a,b,1,1)$ gives elements $x_0,y_0$ of order $p$ in an overgroup of $H$ such that $P(x_0,y_0)=a$ and $P(y_0,x_0)=b$.
Define
$$
    D:=[P,\bar P],\qquad X:=DPD,\qquad Y:=\theta(X)=D^{-1}\bar P D^{-1},
$$
and put $S:=XY$ and $L:=XY^{-1}$. Then $\theta(L)=L^{-1}$ and $\theta(D)=D^{-1}$. Moreover, since $\bar P P=P\bar P D^{-1}$, we have
$$
    S=DP\bar P D^{-1},\qquad \theta(S)=YX=D^{-1}P\bar P=D^{-2}SD.
$$
Thus imposing $\theta(S)=S$ makes $X$ and $Y$ commute and gives $(D^2)^S=D$. We shall take $t_0$ to be a power of the image of $D$.

Put $\lambda:=243p$. A direct calculation gives $2^{243}\equiv1\pmod p$. Raising to the $p$-th power and using the binomial theorem gives $2^\lambda\equiv1\pmod{p^2}$, so $g^\lambda=1$ in $I$. If $s$ acts as $\sigma$, then $s^\lambda$ centralises every $w_i$. Taking $U=S^\lambda$ would, however, leave us with the problem of deducing $\theta(S)=S$ from equality of the $\lambda$-th powers. Instead we use a familiar property of dihedral Artin groups. When the defining relation has odd length, conjugation by the Garside element interchanges the standard generators~\cite[Lem.~5.2 and the corollary to Thm.~7.2]{brieskorn1972artin}. We give the short calculation below.

We can now anticipate which power of $D$ to use. Once $\theta(S)=S$ and $U=S^\lambda$, the centrality of $U^p$ makes conjugation by $S^{-\lambda p}$ trivial. Conjugation by $S^{-1}$ squares $D$, so $D^{2^{\lambda p}-1}=1$. We can therefore obtain an element of order dividing $p^2$ by taking the following power of $D$.

\begin{construction}\label{con:uncanny-word}\label{con:stage-three}\label{const:stage-three}
    Put
    $$
        U:=(S\theta(S))^{(\lambda-1)/2}S,\qquad d:=2^{\lambda p}-1,\qquad D_0:=D^{d/p^2}.
    $$
    Here $p^2$ divides $d$ since $2^\lambda=1$ in $I$. Define
    $$
        \Phi\colon F_I\longrightarrow F',\qquad \Phi(z_i):=L^{D_0^i}\qquad(0\leq i<p^2).
    $$
    For $W_1\in F_I$ put $W_2:=\Phi(W_1)$. Both $U$ and $W_2$ belong to $F'$ since $P,\bar P\in F'$.
\end{construction}

\subsection{The induced homomorphism}

The two centrality conditions in Definition~\ref{def:uncanny-group} have different roles. Together with $\theta(U)=U$, the first forces $\theta(S)=S$ and $U=S^\lambda$. Thus $U$ will centralise the image of $F_I$. The second then ensures that $W_2$ centralises this image too. We shall see the reason for the exponent two in $U^{-2}W_2$ when we factor $W_2$ in Stage~III.

\begin{lemma}\label{lem:uncanny-embedding}
    For every $W_1\in F_I$ the substitution $\Phi$ induces a homomorphism
    $$
        \overline{\Phi}\colon \mathcal G_1(W_1)\longrightarrow \mathcal G_2(\Phi(W_1)),\qquad z_i\longmapsto\Phi(z_i).
    $$
    If $W_1$ has order $p$ in $\mathcal G_1(W_1)$, then $\overline{\Phi}$ is injective.
\end{lemma}

\begin{proof}
    We first prove that this homomorphism is well-defined. 
    As above, put $W_2:=\Phi(W_1)$ and work first in $\mathcal G_2(W_2)$. Write $s$, $s_1$, $u$ for the respective images of $S$, $\theta(S)$, $U$. Reading the alternating word from either end gives
    $$
        s\theta(u)=us_1,\qquad s_1u=\theta(u)s.
    $$
    Since $\theta(u)=u$, conjugation by $u$ interchanges $s$ and $s_1$. But $u^p$ is central and $p$ is odd, so $s=s_1$ and $u=s^\lambda$.

    Write $t,t_0,\ell$ for the images of $D,D_0,L$. By the calculation above, the images of $X$ and $Y$ commute, so $\ell^s=\ell$, and we have $t^{s^{-1}}=t^2$. Since $s^{\lambda p}=u^p$ is central,
    $$
        t=t^{s^{-\lambda p}}=t^{2^{\lambda p}}.
    $$
    Hence $t^d=1$ and $t_0^{p^2}=1$. In particular $(t_0^2)^s=t_0$ gives $t_0^s=t_0^g$. It follows that the images $w_i:=\ell^{t_0^i}$ of the words $\Phi(z_i)$ satisfy
    $$
        w_i^{t_0}=w_{i+1},\qquad w_i^s=w_{gi},\qquad \theta(w_i)=w_{-i}^{-1}.
    $$

    As $g^\lambda=1$ in $I$, the element $u=s^\lambda$ centralises every $w_i$ and $t_0$. It also commutes with $s$. Since $u^{-2}W_2$ is central, $W_2$ likewise commutes with every $w_i$, with $t_0$ and with $s$. Thus the image of $W_1$ commutes with all the $w_i$ and is fixed by the three displayed actions, the last by the relation $\theta(W_2)=W_2$. Finally $W_2^p=1$. This verifies the defining relations of $\mathcal G_1(W_1)$, since $\tau,\sigma,\iota$ generate $\Gamma$. In particular, $\Phi$ is well-defined. 

    We now prove the second assertion of this lemma, that if $W_1$ has order $p$ in $\mathcal G_1(W_1)$, then $\overline{\Phi}$ is injective.
    Put $K :=\mathcal G_1(W_1)$ and suppose that the image $\eta$ of $W_1$ in $K$ has order $p$. We shall construct an overgroup of $K$ and evaluate $x$ and $y$ there so that all nine relations hold and $\Phi(z_i)$ evaluates to $z_i$ for every $i$. This will prove injectivity. In this evaluation we can even arrange that $W_2=U^2$.

    We now reuse $t,s,t_0$ for elements in a new group. We want $t_0$ and $s$ to act on $K$ by $\tau$ and $\sigma$ respectively. To adjoin a root $t$ with $t^{d/p^2}=t_0$ without prescribing an action of $t$ on $K$, we shall use an amalgamated free product.
    Form the semidirect product
    $$
        J:=\langle t\rangle\rtimes\langle s\rangle,\qquad |t|=d,\qquad |s|=\lambda p,\qquad t^{s^{-1}}=t^2.
    $$
    This is well defined since $2^{\lambda p}\equiv1\pmod d$. Put $t_0:=t^{d/p^2}$, $f:=s^\lambda$ and $J_0:=\langle t_0,s\rangle$. Then $t_0$ has order $p^2$ and $t_0^s=t_0^g$. In particular $f$ is central in $J_0$ and has order $p$.

    Let $t_0$ and $s$ act on $K$ by $\tau$ and $\sigma$ respectively, so that
    $$
        z_i^{t_0}=z_{i+1},\qquad z_i^s=z_{gi}.
    $$
    Indeed, $z_i^{s^{-1}t_0s}=z_{(2i+1)g}=z_{i+g}$, so these actions respect $t_0^s=t_0^g$. They also respect the orders of $t_0,s$. Thus we may form $K\rtimes J_0$. Both $\eta$ and $f$ are central in this group, since $\tau,\sigma$ fix $\eta$ and $g^\lambda=1$ in $I$.

    The intended values of $W_2$ and $U$ are $\eta$ and $f$ respectively. We therefore identify $\eta$ with $f^2$ and then adjoin the rest of $J$. More precisely, put
    $$
        N:=(K\rtimes J_0)/\langle\eta f^{-2}\rangle,\qquad M:=N\ast_{J_0}J.
    $$
    Since $\eta$ and $f^2$ each have order $p$, the subgroup $\langle\eta f^{-2}\rangle$ meets both $K$ and $J_0$ trivially. Thus both embed in $N$, and the normal form theorem for amalgamated free products gives $K\leq M$.

    Put $\ell:=z_0$, so that $\ell^s=\ell$. We seek commuting elements $k$, $h$ with $kh=s$ and $kh^{-1}=\ell$. Equivalently, we need a square root of $s\ell$ commuting with $s$. Embed $M$ diagonally in
    $$
        H:=(M\times M)\rtimes\langle q\rangle,
    $$
    where $q$ has order two and interchanges the factors. Put $k:=(s\ell,1)q$ and $h:=k^{-1}s$. Then $k$ commutes with the diagonal copy of $s$ and
    $$
        k^2=(s\ell,s\ell)=s\ell.
    $$
    Thus $kh=hk=s$ and $kh^{-1}=\ell$, irrespective of the order of $\ell$.

    To reverse the change of variables,  put $a:=t^{-1}kt^{-1}$ and $b:=tht$. Since $t^2s=st$, we have
    $$
        ab=t^{-1}st=ts,\qquad ba=tst^{-1}=ab\,t^{-1}.
    $$
    Hence $[a,b]=t$.

    Finally, apply Proposition~\ref{prop:asymmetric-coding} to $(a,b,1,1)$ in $H$. We obtain elements $x_0,y_0$ of order $p$ in an overgroup of $H$ with $P(x_0,y_0)=a$ and $\bar P(x_0,y_0)=b$. 
    In the remainder of the proof we write each word in $x,y$ for its value at $(x_0,y_0)$. We apply $\theta$ before evaluating, so that $\theta(V)$ denotes $V(y_0,x_0)$ for every word $V\in F(x,y)$. With this convention we obtain
    $$
        D=t,\qquad X=k,\qquad Y=h,\qquad S=\theta(S)=s,\qquad L=\ell.
    $$
    In particular $U=\theta(U)=f$ and $\Phi(z_i)=\ell^{t_0^i}=z_i$.

    To evaluate the word obtained by interchanging $x$ and $y$ in $W_2$, it suffices to check what happens to the individual letters. Since $\theta(D_0)=D_0^{-1}$ and $\theta(L)=L^{-1}$, the word $\theta(\Phi(z_i))$ evaluates to $(\ell^{-1})^{t_0^{-i}}=z_{-i}^{-1}$. Consequently
    $$
        W_2=\eta=f^2,\qquad \theta(W_2)=\iota(W_1)=\eta.
    $$
    Thus $W_2^p=U^p=U^{-2}W_2=1$, and all nine relations hold. The resulting homomorphism from $\mathcal G_2(W_2)$ to the overgroup restricts along $\overline{\Phi}$ to the original embedding of $K$, as required.
\end{proof}

We now have all we need to deduce the Uncanny Word Theorem~(\ref{thm:uncanny-word}), concluding the second stage of our construction.

\begin{proof}[Proof of the Uncanny Word Theorem~(\ref{thm:uncanny-word})]
    Apply the Clever Word Theorem~(\ref{thm:clever-word}) to $G,W$ and put $W_2:=\Phi(W_1)$ as in Construction~\ref{con:uncanny-word}. This gives $W_2\in F(x,y)'$ effectively. If $W=_G1$, then $W_1=1$ in $\mathcal G_1(W_1)$, so its image $W_2$ is trivial in $\mathcal G_2(W_2)$ by Lemma~\ref{lem:uncanny-embedding}. If $W\ne_G1$, then $W_1$ has order $p$ and the same lemma embeds $\mathcal G_1(W_1)$ in $\mathcal G_2(W_2)$. This preserves the order of $W_1$ and gives the required central extension of $G$.
\end{proof}

\section{Stage III. From nine relators to two}\label{sec:magic}

We now reach the final stage of our construction, and prove the promised Magic Word Theorem. Recall the definition of our main parser presentations.

\begin{definition}\label{def:ad-rab-presentations}
    \MagicWordDefinitionText
\end{definition}

We must prove the following.

\begin{theorem}[The Magic Word Theorem]\label{thm:main-tech}
    \MagicWordTheoremText{\label{itm:gw-contains-central-extension}}
\end{theorem}

This is the statement given in Section~\ref{sec:MWT}. We have reduced the nine defining relations of the Uncanny Word Theorem~(\ref{thm:uncanny-word}) to two, of which only the commutator relation depends on the input. Note that the same word works for both signs. In this instantiation, when $W\ne_G1$ note that the order of $W_\ast$ in $\mathcal G^\varepsilon(W_\ast)$ is at least $p$, rather than exactly $p$. This suffices for the applications below.

Recall that the presentation in Definition~\ref{def:uncanny-group} is symmetric under the interchange of $x$ and $y$. Put $k:=(p+1)/4$ and $Y:=(a^k)^b$. The Baumslag--Solitar relation gives
$$
    Y^4=(a^{p+1})^b=a^{\varepsilon p},
$$
so conjugation by $Y^2$ interchanges the entries of each of the pairs
$$
    (a,a^{Y^2}),\qquad (a^Y,a^{Y^3}).
$$
We shall split $W_2$ as $U(U^{-1}W_2)$ and evaluate one factor on each pair. 
In the presence of the Baumslag--Solitar relation, imposing $[W_\ast,b]=1$ will force each entry of the first pair to commute with each entry of the second.
This will allow us to compare the two factors and recover all nine relations modulo the centre of the subgroup generated by the first pair.

\begin{construction}\label{con:magic-word}\label{con:stage-four}\label{const:stage-four}
    Let $U$ be the fixed word in Definition~\ref{def:uncanny-group}. Given $W_2\in F(x,y)'$, put $k:=(p+1)/4$, $Y:=(a^k)^b$ and
    $$
        E:=U(a,a^{Y^2})\,(U^{-1}W_2)(a^Y,a^{Y^3}),\qquad
        W_\ast:=[a,Y]^b E^{-1}.
    $$
    Then $W_\ast\in F(a,b)'$ since $U,W_2\in F(x,y)'$.
\end{construction}

To see explicitly where the input occurs, let $\Psi\colon F(x,y)\to F(a,b)$ take $x$ to $a^Y$ and $y$ to $a^{Y^3}$. Expanding $E^{-1}$ gives
$$
    W_\ast=[a,Y]^b\,\Psi(W_2)^{-1}\,\Psi(U)\,U(a,a^{Y^2})^{-1}.
$$
Thus for $W_2=\Phi(W_1)$ this is the formula $W_\ast=P_0\,\Omega(W_1)^{-1}Q_0$, where
$$
    P_0:=[a,Y]^b,\qquad \Omega:=\Psi\circ\Phi,\qquad Q_0:=\Psi(U)\,U(a,a^{Y^2})^{-1}.
$$
The expansion above describes the special case $W_2=\Phi(W_1)$ of Construction~\ref{con:uncanny-word}. The proof of the next proposition uses only the presentation in Definition~\ref{def:uncanny-group} and the fact that $U,W_2\in F(x,y)'$.

To simplify the notation of this section, let us fix a sign $\varepsilon$ and write $\mathcal G:=\mathcal G^\varepsilon(W_\ast)$. In $\mathcal G$ put
$$
    q:=Y(a,b),\qquad c:=a^{q^2},\qquad J:=\langle a,c\rangle.
$$
We will prove the following proposition.

\begin{proposition}\label{prop:magic-transfer}
    Let $W_2$ and $W_\ast$ be as in Construction~\ref{con:magic-word}.
    \begin{enumerate}
        \item\label{itm:magic-transfer-1} If $W_2=1$ in $\mathcal G_2(W_2)$, then $W_\ast=1$ in $\mathcal G$.
        \item\label{itm:magic-transfer-2} If $W_2$ has order $p$ in $\mathcal G_2(W_2)$, then $W_\ast$ has order at least $p$ in $\mathcal G$ and the assignment $a\mapsto x$, $c\mapsto y$ defines a central extension $J\twoheadrightarrow\mathcal G_2(W_2)$.
    \end{enumerate}
\end{proposition}

The proof of the above will be broken down into several steps.
We shall first obtain an epimorphism $\mathcal G_2(W_2)\twoheadrightarrow J/Z(J)$. In the second case we shall also map $J$ onto $\mathcal G_2(W_2)$ so that the composite
$$
    J\twoheadrightarrow\mathcal G_2(W_2)\twoheadrightarrow J/Z(J)
$$
is the natural projection. This will give the centrality of the kernel in~(2).

\subsection{The two pairs of generators}

Write
$$
    u:=U(a,c),\qquad w:=W_2(a,c),\qquad v:=u^{-2}w,
$$
and put $d:=[a,q]$ and $e:=E(a,b)$. Then
$$
    w=u^2v,\qquad e=u(uv)^q,\qquad W_\ast=d^b e^{-1}.
$$
Suppose for a moment that all the conjugates of $u$ and $v$ by powers of $q$ commute pairwise. 
We would then have $\prod_{i=0}^3 e^{q^i}=\prod_{i=0}^3 w^{q^i}$.
Indeed, each conjugate of $u$ occurs twice and each conjugate of $v$ once. This explains the appearance of $U^{-2}W_2$ in the presentation of $\mathcal G_2(W_2)$.

To make $J$ and $J^q$ commute it suffices to arrange that $a$ commutes with $a^q$, or equivalently with $d=a^{-1}a^q$. We shall deduce this from the single relation $[W_\ast,b]=1$ in the presence of the Baumslag--Solitar relation.

\begin{lemma}\label{lem:test-group-commutation}
    In $\mathcal G$ we have
    $$
        [J,J^q]=1,\qquad [q,e]=1,\qquad e^p\in Z(\mathcal G).
    $$
    If $e$ is central in $\mathcal G$, then $W_\ast=1$.
\end{lemma}

\begin{proof}
    Since $q^4=a^{\varepsilon p}$, the element $a^p$ is central in $\langle a,q\rangle$. In particular $d$ commutes with $a^{p(p+1)}$, so $d^b$ commutes with $(a^{p(p+1)})^b=a^{\varepsilon p^2}$. As $e\in\langle a,q\rangle$, it follows that $W_\ast=d^b e^{-1}$ commutes with $a^{p^2}$.

    Applying the first defining relation twice gives
    $$
        (a^{(p+1)^2})^{b^2}=(a^{\varepsilon p(p+1)})^b=a^{p^2}.
    $$
    Since $W_\ast$ commutes with $b$, it commutes with $a^{(p+1)^2}$ as well as $a^{p^2}$. The exponents are coprime, so $W_\ast$ commutes with $a$ and is therefore central.

    Now $d^b=W_\ast e$ commutes with $a^{\varepsilon p}=(a^{p+1})^b$. Thus $d$ commutes with $a^{p+1}$ and with $a^p$, hence with $a$. It follows that $a^q=ad$ commutes with $a$ and $d^p=[a^p,q]=1$. Conjugating $[a^k,d]=1$ by $b$ gives $[q,d^b]=1$. Since $d^b=W_\ast e$ and $W_\ast$ is central, we obtain $[q,e]=1$ and $e^p=W_\ast^{-p}\in Z(\mathcal G)$. Conjugating $[a,a^q]=1$ by powers of $q$ shows that consecutive elements in the cyclic list $a,a^q,c,c^q$ commute. Thus $[J,J^q]=1$.

    If $e$ is central in $\mathcal G$, then $d^b=W_\ast e$ and $d$ are central too. Consequently $d^4=[a,q^4]=1$. Together with $d^p=1$ this gives $d=1$. Now $c=a$, so $u=U(a,a)=1$ and $w=W_2(a,a)=1$ since $U,W_2\in F(x,y)'$. Hence $e=1$ and $W_\ast=1$.
\end{proof}

If $J$ and $J^q$ met trivially, we could compare the two factors of $e=e^q$ separately. In general the comparison gives equalities modulo $J\cap J^q$. Since the two subgroups commute, their intersection is central in $JJ^q$.

\begin{lemma}\label{lem:four-conjugates}
    Put $D:=J\cap J^q$. Then $a^p,c^p,u^p\in Z(J)$ and the elements
    $$
        v,\qquad h:=u^{q^2}u^{-1},\qquad \ell:=w^{q^2}w^{-1}
    $$
    lie in $D$. Moreover $q^2$ inverts $h$ and $\ell$, the four conjugates $w^{q^i}$ commute pairwise and
    $$
        e^4=\prod_{i=0}^3 w^{q^i}.
    $$
\end{lemma}

\begin{proof}
    We have $c^p=a^p\in Z(J)$ since $q^4=a^{\varepsilon p}$. Since $q$ interchanges $J$ and $J^q$, we have $D^q=D$. By Lemma~\ref{lem:test-group-commutation}, $e=e^q$, so
    $$
        u^q u v^q=u u^q v^q=e=e^q=u^q u^{q^2}v^{q^2}.
    $$
    Cancelling $u^q$ on the left gives $v^q=u^{-1}u^{q^2}v^{q^2}\in J$. Thus $v^q\in D$, whence $v\in D\leq Z(JJ^q)$. Also $e^p=u^p((uv)^p)^q$ is central in $\mathcal G$ and the second factor centralises $J$, so $u^p\in Z(J)$.

    Since $v^q(v^{q^2})^{-1}=u^{-1}u^{q^2}$ is central in $J$, we obtain
    $$
        h=(v^{q^2})^{-1}v^q\in D,\qquad \ell=h^2v^{q^2}v^{-1}\in D.
    $$
    Conjugation by $q^2$ inverts both $h$ and $\ell$ since $q^4$ centralises $J$. The four conjugates $u^{q^i}$ commute pairwise. Indeed, consecutive ones lie in commuting subgroups and opposite ones differ by an element of $D$. All the conjugates of $v$ by powers of $q$ lie in $D$. Thus we may rearrange the factors to get
    $$
        e^4=\prod_{i=0}^3 e^{q^i}
        =\prod_{i=0}^3 (u^2v)^{q^i}
        =\prod_{i=0}^3 w^{q^i}.
    $$
\end{proof}

\subsection{Recovering the nine relations}

We can now compare $J$ with $\mathcal G_2(W_2)$. The following calculation will serve both parts of Proposition~\ref{prop:magic-transfer}.

\begin{lemma}\label{lem:magic-comparison}
    The assignment $x\mapsto aZ(J)$, $y\mapsto cZ(J)$ defines an epimorphism $\mathcal G_2(W_2)\twoheadrightarrow J/Z(J)$. If $W_2=1$ in $\mathcal G_2(W_2)$, then
    $$
        w\in\langle w^p,h,\ell\rangle.
    $$
\end{lemma}

\begin{proof}
    Conjugation by $q^2$ interchanges $a$ and $c$. Thus Lemma~\ref{lem:four-conjugates} gives the following values for the defining relators.
    $$
        \begin{array}{c|c}
            \text{Relators of }\mathcal G_2(W_2) & \text{Values at }(a,c)\\ \hline
            x^p,\ y^p & a^p,\ c^p\\
            W_2^p & w^p=u^{2p}v^p\\
            \theta(U)U^{-1},\ \theta(W_2)W_2^{-1} & h,\ \ell\\
            {[U^p,x],\ [U^p,y]} & 1,\ 1\\
            {[U^{-2}W_2,x],\ [U^{-2}W_2,y]} & 1,\ 1
        \end{array}
    $$
    Every entry in the right-hand column is central in $J$, giving the required epimorphism.

    If $W_2=1$ in $\mathcal G_2(W_2)$, write $W_2$ in $F(x,y)$ as a product of conjugates of the defining relators and their inverses. Only $x^p$ and $y^p$ have nonzero images in the abelianisation of $F(x,y)$, and these images are linearly independent. Since $W_2\in F(x,y)'$, each of these two relators occurs with total exponent zero. On evaluation in $J$ the conjugations have no effect by centrality, so the contributions of $a^p$ and $c^p$ cancel. This leaves $w\in\langle w^p,h,\ell\rangle$.
\end{proof}

\begin{proof}[Proof of Proposition~\ref{prop:magic-transfer}(\ref{itm:magic-transfer-1})]
    Suppose $W_2=1$ in $\mathcal G_2(W_2)$. By Lemma~\ref{lem:magic-comparison}, we have
    $$
        w=w^{pj}h^m \ell^n
    $$
    for some integers $j,m,n$. For $i=0,1,2,3$, conjugate this equality by $q^i$. Then multiply the four resulting equalities.
    The conjugates of $h,\ell$ lie in $D$ and cancel in opposite pairs since $q^2$ inverts both elements. The conjugates of $w$ commute, so Lemma~\ref{lem:four-conjugates} gives
    $$
        e^4=\prod_{i=0}^3 w^{q^i}
        =\left(\prod_{i=0}^3 w^{q^i}\right)^{pj}=e^{4pj}.
    $$
    Thus $e^4$ is central in $\mathcal G$ since $e^p$ is central. As $4$ and $p$ are coprime, $e$ is central too. Lemma~\ref{lem:test-group-commutation} gives $W_\ast=1$.
\end{proof}

\subsection{Recovering the group of Stage~II}

We have seen that $J$ and $J^q$ commute and that the value of $U^{-2}W_2$ belongs to their intersection. We now build two commuting copies of $\mathcal G_2(W_2)$ in which the values of $U^{-2}W_2$ agree. We shall also identify the two values of $U^p$ so that the value of $E$ has order dividing $p$.

\begin{proof}[Proof of Proposition~\ref{prop:magic-transfer}(\ref{itm:magic-transfer-2})]
    Suppose $W_2$ has order $p$ in $K:=\mathcal G_2(W_2)$. We shall construct a homomorphism from $\mathcal G$ to an overgroup of $K$ which detects $W_\ast$ and gives an epimorphism $J\twoheadrightarrow K$.

    Write $x_0$, $x_2$ for the images of $x$, $y$ in $K$ and put $u_0:=U(x_0,x_2)$ and $z:=u_0^{-2}W_2(x_0,x_2)$. The interchange $\theta$ fixes $u_0,z$, and $C_0:=\langle u_0^p,z\rangle\leq Z(K)$. Form the central product
    $$
        K_0:=(K\times K)/\{(r,r^{-1})\mid r\in C_0\}.
    $$
    The subgroup factored out meets each factor trivially. Write $(g,h)$ for the image of a pair and identify $K$ with the first factor, so $r=(r,1)=(1,r)$ for $r\in C_0$.

    Form $L_0:=K_0\rtimes\langle t\rangle$, where $t$ has infinite order and $(g,h)^t:=(h,\theta(g))$. This action is well defined since $\theta$ fixes $C_0$ pointwise. Its fourth power is trivial, so $t^4$ is central.

    We need images $A$, $S$ of $a$, $Y$ satisfying $S^4=A^{\varepsilon p}$, with $A^k$ and $S$ of the same order since they are to be conjugate. We can give both infinite order by putting
    $$
        A:=x_0t^{4\varepsilon},\qquad S:=t^p.
    $$
    Indeed $A^{\varepsilon p}=t^{4p}=S^4$ since $x_0^p=1$. Since $p\equiv-1\pmod4$, we have $(g,h)^S=(\theta(h),g)$, so
    $$
        A^{S^2}=x_2t^{4\varepsilon},\qquad \delta:=[A,S]=(x_0^{-1},x_0).
    $$
    Since $U,W_2\in F(x,y)'$, the central powers of $t$ cancel when we evaluate these words at $A$ and $A^{S^2}$. Thus the intended value of $E$ is
    $$
        E_0:=u_0(u_0z)^S=(u_0,u_0)z.
    $$
    In particular $[A,\delta]=[S,E_0]=1$.

    Both $\delta$ and $E_0$ have order $p$. Indeed $\delta^p=1$, and $\delta=1$ would give $x_0\in C_0$, making $K$ abelian, contrary to $W_2\in F(x,y)'$ having nontrivial image. Since the two copies of $u_0^p$ agree,
    $$
        E_0^p=u_0^{2p}z^p=(u_0^2z)^p=1.
    $$
    If $E_0=1$, then its representative $(u_0z,u_0)$ in $K\times K$ belongs to the subgroup factored out. Thus $u_0z=r$ and $u_0=r^{-1}$ for some $r\in C_0$, giving $W_2(x_0,x_2)=u_0^2z=1$, a contradiction.

    We want a stable letter $b'$ to take $A^k$ to $S$ by conjugation. Since the value of $W_\ast$ will be $\delta^{b'}E_0^{-1}$, we also want $b'$ to take $\delta$ to $E_0$ times a nontrivial element fixed by $b'$. Adjoin a direct factor $\langle \zeta\rangle$ of order $p$ to $L_0$ and consider the correspondence
    $$
        (A^k,\delta,\zeta)\longmapsto(S,E_0\zeta,\zeta).
    $$
    Each triple generates a copy of $\mathbb Z\times C_p\times C_p$ with the indicated generators. The entries commute, the last two generate $C_p\times C_p$ since $\zeta$ generates a separate factor, and the first entries project to $t^{\varepsilon(p+1)}$ and $t^p$ in $\langle t\rangle$.

    Form the HNN extension $L$ of $L_0\times\langle \zeta\rangle$ with stable letter $b'$ conjugating the first triple to the second. The base embeds by the normal form theorem. Now $Y(A,b')=(A^k)^{b'}=S$, so
    $$
        (A^{p+1})^{b'}=S^4=A^{\varepsilon p},\qquad
        W_\ast(A,b')=\delta^{b'}E_0^{-1}=\zeta.
    $$
    Since $b'$ fixes $\zeta$, the assignment $a\mapsto A$, $b\mapsto b'$ defines a homomorphism $\mathcal G\to L$. Since $W_\ast$ maps to $\zeta$, which has order $p$, the order of $W_\ast$ in $\mathcal G$ is either infinite or a multiple of $p$.
    The images of $a,c$ are $x_0t^{4\varepsilon},x_2t^{4\varepsilon}$ in $K\times\langle t^4\rangle$. Restricting to $J$ and projecting to $K$ gives an epimorphism $\beta\colon J\twoheadrightarrow K$ taking $a,c$ to $x_0,x_2$ respectively.

    Composing $\beta$ with the map of Lemma~\ref{lem:magic-comparison} gives
    $$
        J\xrightarrow{\beta}K\twoheadrightarrow J/Z(J).
    $$
    The composite agrees with the natural projection on $a,c$ and hence on $J$. Thus $\ker\beta\leq Z(J)$.
\end{proof}

\subsection{Composing the two central extensions}

We are almost ready to conclude the proof of the \MWT{}.

First, a quick remark is in order.
For a nontrivial input, the Uncanny Word Theorem gives a central extension of the input group inside $\mathcal G_2(W_2)$. Proposition~\ref{prop:magic-transfer} gives a further central extension of $\mathcal G_2(W_2)$ inside $\mathcal G^\varepsilon(W_\ast)$. 
First restrict the epimorphism onto $\mathcal G_2(W_2)$ to the preimage of the subgroup mapping onto the input group. The kernel of the resulting composite need not be central, but it does centralise the derived subgroup of its domain.
We therefore begin by embedding $G$ in the derived subgroup of a finitely presented group.

\begin{proof}[Proof of the Magic Word Theorem~(\ref{thm:main-tech})]
    Given $G=\langle S\mid\mathcal R\rangle$ and $W\in F(S)$, put
    $$
        H:=\langle G,t,s_g\ (g\in S)\mid t^{s_g}=tg\ (g\in S)\rangle.
    $$
    This is a multiple HNN extension of $G\ast\langle t\rangle$, since $t$ and each $tg$ have infinite order by projection to $\langle t\rangle$. Thus $G$ embeds in $H$, and $g=[t,s_g]$ for every $g\in S$ gives $G\leq H'$.

    Apply the Uncanny Word Theorem~(\ref{thm:uncanny-word}) to $H$ and the same word $W$. Take the resulting word $W_2$ and form $W_\ast$ by Construction~\ref{con:magic-word}. This gives $W_\ast\in F(a,b)'$ effectively and independently of the sign. Write $K:=\mathcal G_2(W_2)$ and fix $\varepsilon\in\{1,-1\}$.

    If $W=_G1$, then $W=_H1$, so $W_2=1$ in $K$. Proposition~\ref{prop:magic-transfer}(1) gives $W_\ast=1$ in $\mathcal G^\varepsilon(W_\ast)$.

    Suppose $W\ne_G1$. Then $W\ne_H1$, so $W_2$ has order $p$ in $K$ and there is a central extension $\pi\colon L\twoheadrightarrow H$ with $L\leq K$. By Proposition~\ref{prop:magic-transfer}(2), $W_\ast$ has order at least $p$ in $\mathcal G^\varepsilon(W_\ast)$ and there is a central extension $\beta\colon J\twoheadrightarrow K$ with $J\leq\mathcal G^\varepsilon(W_\ast)$.

    Put $M:=\beta^{-1}(L)$ and let $N$ be the kernel of the composite
    $$
        M\xrightarrow{\beta}L\xrightarrow{\pi}H.
    $$
    Since $\beta(N)\leq Z(L)$, we have $[N,M]\leq\ker\beta\leq Z(M)$. Thus conjugation by each element of $N$ multiplies every element of $M$ by a central factor and hence fixes every commutator. It follows that $[N,M']=1$. Restricting the composite to $M'$ gives an epimorphism onto $H'$ with central kernel $N\cap M'$. Since $G\leq H'$, its restriction to the preimage of $G$ in $M'$ is the required central extension of $G$.
\end{proof}

\section{Deducing Theorems~\ref{thm:univ-2-rel} and \ref{thm:ad-rab}}\label{sec:applications}

In this final section we describe how to deduce the main results of this paper from our technical construction, Theorem~\ref{thm:main-tech}.

\subsection{A universal two-relator group}

We begin by proving Theorem~\ref{thm:univ-2-rel}, which asserts that there exists a universal group admitting a two-generator, two-relator semigroup presentation. 

We can prove immediately that the groups $\mathcal G^-(W)$ admit two-relator semigroup presentations, using a  construction of Campbell--Mitchell--Ru\v{s}kuc \cite{CMR02semigroup}.



\begin{proposition}\label{prop:2-rel-semigroup-pres}
    Given $W \in F(a,b)$, the group $\mathcal G^-(W)$ admits a two-generator, two-relator semigroup presentation.
\end{proposition}

\begin{proof}
Put $s:=b$ and $t:=b^{-1}a$, so that $a=st$. Under this generating set, the first defining relation of $\mathcal G^-(W)$ becomes $E=1$, where
\[
 E:=s^{-1}(st)^{p+1}s(st)^p=t(st)^p\,s(st)^p.
\]
Indeed, this is essentially Higman's observation that $BS(m,-n)$ with $m,n \geq 0$ admits a positive presentation; see  \cite[p.~166]{Bau71}.

Note that $E$ contains the subword $s^2$, where the middle $s$ meets the final $(st)^p$. We can see that $s$ and $t$ generate our group as a semigroup as for each $u\in\{s,t\}$, we can find a cyclic permutation of $E$ of the form $uQ$, where $Q$ is a nonempty word containing no inverses of generators. Since $uQ=1$ in $\mathcal G^-(W)$, the word $Q$ represents the inverse  $u^{-1}$. 
Applying \cite[Prop.~2.4]{CMR02semigroup}, we deduce that $\mathcal G^-(W)$ admits a two-generator, two-relator semigroup presentation.
\end{proof}

\begin{remark}\label{rem:g-pos-semigroup}
    Interestingly, for the magic words $W_\ast$ which we built in Construction~\ref{const:stage-four}, the groups $\mathcal G^+(W_\ast)$ require precisely three defining relations as semigroups. Indeed, by \cite[p.~32 and Prop.~2.5]{CMR02semigroup}, it suffices to show that these groups cannot be generated as semigroups by two elements.

    To see this, consider the homomorphism from $\mathcal G^+(W_\ast)$ to the group of orientation-preserving affine transformations of the real line given by
    $$
        a \mapsto (x \mapsto x+1), \qquad b \mapsto \left(x \mapsto \frac{p+1}{p}x\right).
    $$
    Here we act on the line from the left. The word $b^{-1}a^{p+1}b$ acts as translation by $p$. Since $Y=(a^k)^b$ also acts by translation, all the conjugates of $a$ by powers of $Y$ have the same image. Thus $[a,Y]$ maps to the identity. So do both factors of $E$, since $U,W_2\in F(x,y)'$. Hence $W_\ast$ maps to the identity, and in particular this assignment specifies a well-defined homomorphism. 
    
    Suppose that the image were generated as a semigroup by two elements. Since the image is nonabelian, at least one of these elements must have a fixed point $x_0$. But then both of our semigroup generators will map some common closed half-line with endpoint $x_0$ into itself. In particular, the semigroup generated by these two cannot contain the images of both $a$ and $a^{-1}$, a contradiction.
\end{remark}

We will also need the following which follows quickly from results of Bridson \cite{Bri20}; see also \cite[Lem.~10.2]{Ren26}.

\begin{proposition}\label{prop:cent-ext-univ}
        Every central extension of a universal group is universal.
\end{proposition}

\begin{proof}
    Let $\pi\colon E\onto U$ be a central extension with $U$ universal. By \cite[Thm.~A]{Bri20}, there exists a finitely presented acyclic universal group $V$. Since $U$ is universal, we may regard $V$ as a subgroup of $U$.
    Since $H_1(V;\mathbb Z)=H_2(V;\mathbb Z)=0$, \cite[Prop.~2.3(1)--(2)]{Bri20} implies that the identity map $V\to V$ is a universal central extension. Its universal property therefore gives a section of the central extension $\pi^{-1}(V)\onto V$. Thus $V$ embeds in $E$ and so $E$ is universal.
\end{proof}

Using this, it is now easy to deduce Theorem~\ref{thm:univ-2-rel}.

\begin{proof}[Proof of Theorem~\ref{thm:univ-2-rel}]
    Let $U=\langle S\mid\mathcal R\rangle$ be a finitely presented universal group and choose
    $W\in F(S)$ with $W\ne_U1$. By Theorem~\ref{thm:main-tech}(\ref{itm:gw-contains-central-extension}), the group $\mathcal G^-(W_\ast)$ contains a central extension of $U$.
    This subgroup is universal by Proposition~\ref{prop:cent-ext-univ}. Thus $\mathcal G^-(W_\ast)$
    is universal. Applying Proposition~\ref{prop:2-rel-semigroup-pres} to obtain the desired semigroup presentation, we are done.
\end{proof}

\begin{remark}\label{rem:semi-thue}
    Matiyasevich and S\'enizergues \cite[Thm.~4.1]{MS05} constructed a semi-Thue system with three rules for which the common descendant problem is undecidable. Theorem~\ref{thm:univ-2-rel} allows us to reduce this to two rules, even over a two-letter alphabet.
    
    Indeed, inspecting the proof of \cite[Prop.~2.4]{CMR02semigroup}, the semigroup presentation obtained in the proof of Theorem~\ref{thm:univ-2-rel} has defining relations $s=U$ and $t=V$, where $U$ and $V$ are words of length at least two. Consider the semi-Thue system with rules
    $$
    s\longrightarrow U,\qquad t\longrightarrow V.
    $$
    Any two distinct one-step rewrites of a word act on different occurrences of letters, and hence can be performed in either order with the same result. Thus the system has the diamond property and is confluent. It follows that two nonempty words represent the same group element if and only if they have a common descendant, which is therefore undecidable.
    
    Interestingly, the accessibility problem for this system is decidable, since both rules strictly increase length.
\end{remark}

\begin{remark}\label{rem:napkin-calc}
    We conclude this section with a short back-of-the-envelope calculation which may explain the absence of an appendix containing an explicit presentation of our universal two-relator group.

    The second relator of the presentation $\mathcal G^-(W_\ast)$ in the proof of Theorem~\ref{thm:univ-2-rel} is $[W_\ast,b]$. Let us count letters after expanding all the substitutions, before any free reduction. The word $W_1$ of Construction~\ref{con:clever-word} begins with $[z_1^{-1},z_0]$. By Construction~\ref{con:uncanny-word} we have $W_2=\Phi(W_1)$, where
    $$
        \Phi(z_1)=D_0^{-1}LD_0,\qquad D_0=D^{d/p^2},\qquad d=2^{\lambda p}-1,\qquad \lambda=243p.
    $$
    Construction~\ref{con:magic-word} uses $U^{-1}W_2$ to form $W_\ast$. Thus a single occurrence of $D_0$ already contributes at least
    $$
        \frac{d}{p^2}
        =\frac{2^{243\cdot487^2}-1}{487^2}
        =\frac{2^{57\,632\,067}-1}{237\,169}
        >10^{17\,000\,000}
    $$
    letters to the fully expanded relator. This bound is far from tight; we leave the computation of a more accurate lower bound as an exercise to the keen reader.
\end{remark}


\subsection{A balanced Adian--Rabin family}\label{sec:ad-rab}

In this final section, we take Theorem~\ref{thm:main-tech} and use it to construct an Adian--Rabin family. 
Na\"ively, one would like to say that, given the input group $G$ and input word $W$, we have that
$$
W =_G 1 \quad \overset{?}\Longleftrightarrow \quad \text{$\mathcal G^\varepsilon(W_*)$ is trivial}.
$$
From this, it would follow that the given presentations of the $\mathcal G^\varepsilon(W_*)$ form an Adian--Rabin family.
However, this is easily false. Indeed, every group of the form $\mathcal G^\varepsilon(W)$ surjects onto $\Z$ via $a \mapsto 0$, $b \mapsto 1$. To get around this, we will slightly modify our groups to produce a new family.
More precisely, we will modify the positive-signed groups from our family, the $\mathcal G^+(W_\ast)$. The advantage of the positive sign is that killing $b$ in $\mathcal G^+(W_\ast)$ kills the entire group, since the first defining relation then gives $a^{p+1}=a^p$.

\begin{definition}
    Given $W \in F(a,b)$, let $\mathcal P(W)$ be the group given by 
    $$
    \langle a, c\mid (a^{p+1})^{c^3}=a^{p}, \ (W(a,c^3)c)^2 = c^3\rangle,
    $$
    where $p := 487$. 
\end{definition}

\begin{remark}\label{rem:p-semigroup-pres}
    Note that every $\mathcal P(W)$ admits a balanced three-relator semigroup presentation by \cite[Prop.~2.5]{CMR02semigroup}. We do not know whether these groups admit two-relator semigroup presentations.
\end{remark}

To see how these presentations are related to the $\mathcal G^+(W)$, note that we may alternatively have chosen to give $\mathcal P(W)$ via the relative presentation
\begin{align*}
    \mathcal P(W) &= \langle \mathcal G^+(W), \ c \mid c^3 = b, \ (Wc)^2 = b\rangle \\
    &\cong \langle a,b, c\mid (a^{p+1})^b=a^{p},\ [W(a,b),b]=1, \ c^3 = b, \ (Wc)^2 = b\rangle \\
    &\cong \langle a,b, c\mid (a^{p+1})^b=a^{p}, \ c^3 = b, \ (Wc)^2 = b\rangle \\
    &\cong \langle a, c\mid (a^{p+1})^{c^3}=a^{p}, \ (W(a,c^3)c)^2 = c^3\rangle.
\end{align*}
We are able to delete the commutator on the third line since the last two relations of the presentation together imply that $W$ commutes with $b$. The final displayed presentation is just obtained by removing the redundant generator $b$.
We will show that the $\mathcal P(W)$ form an Adian--Rabin family.

To this end, we will use the following proposition for embedding arbitrary groups into overgroups with extra equations.

\begin{proposition}\label{prop:ad-rab-dich}
    Let \(H\) be a group, and \(b,w\in H\) be commuting elements.
    Define
    \[
    K:=\left<H,c\mid c^3=b=\left(wc\right)^2\right>,
    \]
    then the following hold:
    \begin{enumerate}
        \item\label{itm:rel-pres-1} If \(w=1\) in \(H\), then \(K\cong H/\langle\!\langle b\rangle \! \rangle_H\).
        \item\label{itm:rel-pres-2} If \(b\) has infinite order, \(\left<b,w\right>=\left<b\right>\times\left<w\right>\), and \(w\) has either finite order \(n>6\), or infinite order, then the natural map \(H\to K\) is injective.
    \end{enumerate}
\end{proposition}

\begin{proof}
    For (\ref{itm:rel-pres-1}), setting \(w=1\) makes the defining relations immediately give \(c^3=b=c^2\implies b,c=1\).
    Eliminating $c$ leaves the single additional relation $b=1$ on $H$, so $K\cong H/\langle\!\langle b\rangle\!\rangle_H$.

    For (\ref{itm:rel-pres-2}), write \(n:=\ord_H(w)\).
    We will allow \(n=\infty\).
    The idea is to construct a group containing elements \(B,S,C\) which satisfy
    \[
    C^3=B=(SC)^2,
    \]
    with the assignments \(b\mapsto B\) and \(w\mapsto S\) defining an isomorphism \(\left<b,w\right>\cong\left<B,S\right>\).
    We will do this by constructing a central extension of the isometry group of the hyperbolic plane, corresponding to a particular cocycle.
    The homogeneous version of this cocycle appears in \cite[2.3]{BI2009}, and a similar construction appears in \cite{ILM2006}.

    Choose a geodesic triangle \(PQR\) in the hyperbolic plane \(\mathbb{H}^2\) with angles
    \[
    \angle P=\frac{\pi}{n},\ \angle Q=\frac{\pi}{2},\ \angle R=\frac{\pi}{3},
    \]
    which can be done since the angles sum to less than \(\pi\).
    We denote \(\pi/\infty:=0\) and set \(P\) to be an ideal vertex when \(n=\infty\).
    Fix an orientation and consider the group of orientation-preserving isometries \(G:=\operatorname{Isom}^+(\mathbb{H}^2)\), using left-composition of isometries.
    For \(g,h\in G\), define
    \[
    \alpha(g,h):=\operatorname{Area}(P,gP,ghP),
    \]
    where the area is signed according to the ordering of the vertices and ideal vertices are allowed.
    Degenerate triangles will have area zero.
    In \cite{BI2009}, the ideal vertex case is treated by considering the Poincaré disk model and using a basepoint on the boundary circle.
    The fact that \(\alpha\) is a normalised 2-cocycle follows from additivity and isometry invariance of signed area.
    Thus \(E:=G\times\mathbb{R}\) is a group under
    \[
    (g,x)(h,y):=\left(gh,x+y+\alpha(g,h)\right),
    \]
    with \(\{1\}\times\mathbb{R}\) central in \(E\) \cite[Chapter~IV]{cohomologyofgroups}.

    Let \(r_1,r_2,r_3\) be the reflections in the sides \(PQ,PR,QR\) of the triangle, respectively.
    Let \(s:=r_1 r_2\), \(u:=r_3 r_1\), \(v:=us=r_3 r_2\).
    These give rotations about \(P,Q,R\) of orders \(n,2,3\), respectively when \(n\) is finite.
    Note that \(s\) fixes \(P\), and is a parabolic isometry when \(n=\infty\).

    Now in \(E\), set \(S:=(s,0)\), \(U:=(u,0)\), \(V:=US\).
    Since \(s\) fixes \(P\), we have \(S^i=(s^i,0)\) for all \(i\in\mathbb{Z}\). 
    This means that \(S\) is also of order \(n\), and the projection \(\rho\colon E\to G\) is injective on \(\left<S\right>\).
    We also get \(U^2=1\) and \(V=(v,0)\), with \(S=UV\).

    Consider now the element \(Z:=V^3=(1,\alpha(v,v))=(1,\operatorname{Area}(P,vP,v^2P))\).
    The triangle with vertices \(P\), \(vP\), \(v^2P\) is non-degenerate: it is equilateral when \(P\) lies in \(\mathbb{H}^2\), and is an ideal triangle when \(P\) is on the boundary.
    Its signed area is therefore non-zero, meaning that \(Z\) is central and has infinite order (depicted in Figure~\ref{fig:hyptriangle}).

    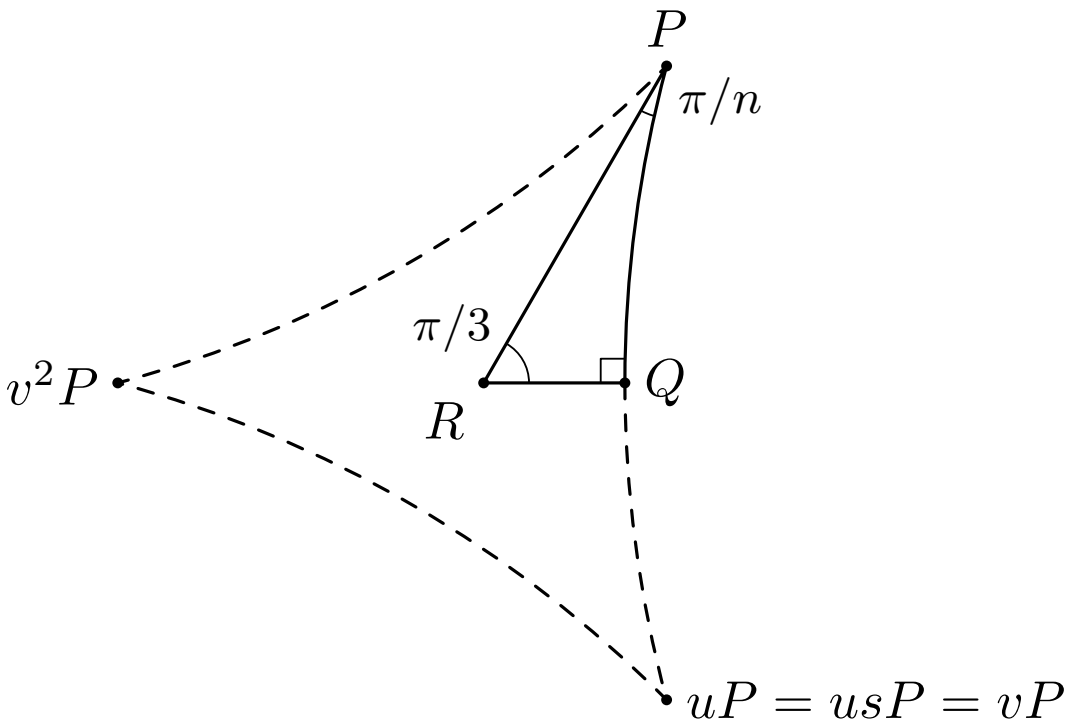
\begin{figure}[h]
        \centering
        \begin{tikzpicture}[scale=4, line width=.6pt,line cap=round, line join=round]
        \pgfmathsetmacro{\orbitradius}{sqrt((sqrt(3)-1)/2)}
        \pgfmathsetmacro{\georadius}{sqrt(3*(sqrt(3)+1)/2)}

        \coordinate (R) at (0,0);
        \coordinate (P) at (60:{sqrt((sqrt(3)-1)/2)});
        \draw (R) -- (P) arc[start angle=165, end angle=180, radius=\georadius]
        coordinate (Q) -- cycle;

        \draw[dashed] (Q) arc[start angle=180, end angle=195, radius=\georadius]
        coordinate (vP)
        arc[start angle=45, end angle=75, radius=\georadius]
        coordinate (vvP)
        arc[start angle=285, end angle=315, radius=\georadius];

        \draw[line width=.35pt] (R) ++(0:.075) arc[start angle=0, end angle=60, radius=.075];
        \path (R) ++(120:.105) node[font=\small] {$\pi/3$};
        \draw[line width=.35pt] (Q) ++(-.04,0) -- ++(0,.04) -- ++(.04,0);
        \draw[line width=.35pt] (P) ++(240:.085) arc[start angle=240, end angle=255, radius=.085];
        \draw[line width=.3pt] (P) node[below right,inner sep=2pt,font=\small] {$\pi/n$};

        \foreach \X in {P,Q,R,vP,vvP}
        \fill (\X) circle[radius=.009];
        \node[above] at (P) {$P$};
        \node[right] at (Q) {$Q$};
        \node[below left] at (R) {$R$};
        \node[right] at (vP) {$uP=usP=vP$};
        \node[left] at (vvP) {$v^2P$};
        \end{tikzpicture}
        \caption{The points $P$, $Q$, $R$, $vP$ and $v^2P$ in the hyperbolic plane (finite case).}
        \label{fig:hyptriangle}
    \end{figure}

    Define elements \(C:=V^2\), \(B:=Z^2\).
    We now get \(C^3=V^6=Z^2=B\), \((SC)^2=(UV^3)^2=(UZ)^2=Z^2=B\).
    The element \(B\) is central, of infinite order, and lies in the kernel of \(\rho\), hence \(\left<B,S\right>=\left<B\right>\times\left<S\right>\).
    The mapping \(b\mapsto B\), \(w\mapsto S\) therefore gives the desired isomorphism \(\left<b,w\right>\cong\left<B,S\right>\).

    Finally, form the amalgamated free product
    $$
        M:=H\ast_{\langle b,w\rangle=\langle B,S\rangle}E.
    $$
    By the normal form theorem for amalgamated free products, the natural map $H\to M$ is injective. Since $C^3=b=(wC)^2$ in $M$, this map factors through the natural map $H\to K$, which is therefore injective.
\end{proof}

\begin{remark}
    The preceding argument also works when \(n=6\), by using a triangle in the Euclidean plane instead of the hyperbolic plane.
    For finite $n \geq 6$, an alternative proof of the second assertion can be deduced from Goldman's work on Shephard groups; see \cite[Lem.~3.2,~3.3]{Gol24}. The infinite order of the central element in question is also a special case of a problem raised by Gobet concerning toric reflection groups \cite[Rem.~3.8]{gobet2024toric}, which was recently answered by Haladjian \cite[Cor.~2.2.37]{Hal25} using Goldman's results. 
\end{remark}

\begin{proof}[Proof of Theorem B]
    Fix a finitely presented group \(G=\left<S \mid R\right>\) with undecidable word problem.
    Given \(W\in F(S)\), let \(W_\ast\in F(a,b)'\) be the word effectively constructed by Theorem \ref{thm:main-tech}.
    Now consider applying the above construction with
    \[
    H:=\mathcal{G}^+(W_\ast)=\left<a,b\mid \left(a^{p+1}\right)^b=a^p, [W_\ast,b]=1\right>
    \]
    to get
    \[
    \mathcal{P}(W_\ast)\cong\langle a, c\mid (a^{p+1})^{c^3}=a^{p}, \ (W_\ast(a,c^3)c)^2 = c^3\rangle.
    \]
    This presentation is effectively computable from \(W\).

    Suppose that \(W=_G 1\).
    By conclusion (1) of Theorem \ref{thm:main-tech}, \(W_\ast=_H1\).
    Conclusion (1) of Proposition \ref{prop:ad-rab-dich} now gives
    \[
    \mathcal{P}(W_\ast)\cong H/\langle\!\langle b\rangle \! \rangle_H.
    \]
    In this quotient, we get \(a^{p+1}=a^p\), thus \(a=1\) and \(\mathcal{P}(W_\ast)\) is the trivial group.

    On the other hand, suppose that \(W\neq_G 1\).
    By conclusion (2) of Theorem \ref{thm:main-tech}, the element \(W_\ast\) has order at least seven in \(H\), possibly infinite.
    The defining relations of \(H\) tell us that \(b\) and \(W_\ast\) commute.
    By considering the homomorphism \(\chi\colon H\to\mathbb{Z}\) given by \(a\mapsto0\), \(b\mapsto1\), we have \(b\) being of infinite order.
    As \(W_\ast\in F(a,b)'\), we necessarily have \(\chi(W_\ast)=0\), so \(\left<b\right>\cap\left<W_\ast\right>=\{1\}\).
    Thus \(\left<b,W_\ast\right>=\left<b\right>\times\left<W_\ast\right>\).

    We may now apply Proposition \ref{prop:ad-rab-dich} (2), deducing that the natural map \(H\to \mathcal{P}(W_\ast)\) is injective.
    As \(H\) is non-trivial by Theorem \ref{thm:main-tech} (2), the group \(\mathcal{P}(W_\ast)\) is also non-trivial.

    We have proved
    \[
    W =_G1\iff\mathcal{P}(W_\ast)\text{ is trivial}.
    \]
    Let \(\mathscr{F}\) be the family of the above two-generator, two-relator presentations for \(\mathcal{P}(W_\ast)\), as \(W\) ranges over \(F(S)\).
    Since the construction is effective, the family \(\mathscr{F}\) is effectively enumerable.
    An algorithm deciding triviality for presentations in \(\mathscr{F}\) would hence decide the word problem in \(G\).
    That would be a contradiction, hence \(\mathscr{F}\) is an Adian--Rabin family.
\end{proof}

\begin{remark}
    It is fun to observe that if we take $G$ in the above argument to itself be a universal group, then we can construct an Adian--Rabin family of balanced two-relator presentations where the non-trivial members are universal. In particular, there can be no algorithm to decide if a given two-relator group is universal. The undecidability of universality in the broader class of all finitely presented groups follows from the Adian--Rabin theorem \cite{Adi57b,Adi58,Rab58}, since being non-universal is a Markov property. 
\end{remark}



\bibliographystyle{abbrv}
\bibliography{references}

\end{document}

%% file: commands.tex
\DeclareMathOperator{\Aut}{Aut}

\DeclareMathOperator{\ord}{ord}

\newcommand{\Z}{\mathbb{Z}}
\newcommand{\N}{\mathbb{N}}

\newcommand{\onto}{\twoheadrightarrow}

\newcommand{\MWT}{Magic Word Theorem~(\ref{thm:main-tech})}

\makeatletter
\newcommand{\myitem}[1]{%
\item[#1]\protected@edef\@currentlabel{#1}%
}
\makeatother

\newtheorem{theorem}{Theorem}[section]
\newtheorem{alphtheorem}{Theorem}

\newtheorem{alphcor}[alphtheorem]{Corollary}
\newtheorem*{theorem*}{Theorem}

\newtheorem{proposition}[theorem]{Proposition}
\newtheorem{lemma}[theorem]{Lemma}

\theoremstyle{definition}
\newtheorem{definition}[theorem]{Definition}

\newtheorem{remark}[theorem]{Remark}
\newtheorem{construction}[theorem]{Construction}